\documentclass{siamart250211}

\usepackage{amssymb}
\usepackage{mathtools}
\usepackage{algpseudocode}
\usepackage{enumitem}
\usepackage{xcolor}
\usepackage{array}
\usepackage{booktabs}
\usepackage[section]{placeins}

\newcounter{alganchor}
\AtBeginEnvironment{algorithmic}{\stepcounter{alganchor}}
\makeatletter
\providecommand*{\theHALG@line}{}
\renewcommand*{\theHALG@line}{\arabic{alganchor}.\arabic{ALG@line}}
\makeatother

\newcommand{\dom}{\Omega}
\newcommand{\domt}[1][t]{\dom(#1)}
\newcommand{\bdy}{\Gamma}
\newcommand{\bdyt}[1][t]{\bdy(#1)}
\newcommand{\spt}{\dom_{T}}
\newcommand{\bdyspt}{\bdy_{T}}
\newcommand{\nor}[1][\y]{\boldsymbol{\nu}_{#1}}
\newcommand{\nord}[1][\y]{\dot{\boldsymbol{\nu}}_{#1}}
\newcommand{\nordd}[1][\y]{\ddot{\boldsymbol{\nu}}_{#1}}
\newcommand{\norddd}[1][\y]{\dddot{\boldsymbol{\nu}}_{#1}}
\newcommand{\tng}[1][\y]{\boldsymbol{\tau}_{#1}}
\newcommand{\curv}{\kappa}
\newcommand{\mytau}{t'}

\newcommand{\veln}{{v_{\mathrm{nl}}}}
\newcommand{\velt}{{v_{\mathrm{tg}}}}

\newcommand{\x}{{\bf x}}
\newcommand{\y}{{\bf y}}
\newcommand{\z}{{\bf z}}
\newcommand{\rr}{{\bf r}}
\newcommand{\xz}{\x_0}
\newcommand{\bb}{{\bf b}}
\newcommand{\rdist}{r}
\newcommand{\sgnx}{\mathrm{sgn}(\x)}
\newcommand{\dx}{\Delta x}
\newcommand{\dt}{\Delta t}

\newcommand{\dcut}{\delta}
\newcommand{\dast}{{\delta_{\ast}}}
\newcommand{\Jref}{J}

\newcommand{\Gheat}{G}

\newcommand{\sig}{\sigma}
\newcommand{\mux}{\mu}

\newcommand{\op}[1]{\mathcal{#1}}
\newcommand{\Sop}{\op{S}}
\newcommand{\Dop}{\op{D}}
\newcommand{\Vop}{\op{V}}
\newcommand{\Iop}{\op{I}}

\newcommand{\pcSH}{\Sop_{H}}
\newcommand{\pcSB}{\Sop_{B}}
\newcommand{\pcSL}{\Sop_{L}}
\newcommand{\pcSA}{\Sop_{A}}
\newcommand{\pcDH}{\Dop_{H}}
\newcommand{\pcDB}{\Dop_{B}}
\newcommand{\pcDL}{\Dop_{L}}
\newcommand{\pcDA}{\Dop_{A}}

\newcommand{\SLP}[1]{\Sop[#1]}
\newcommand{\DLP}[1]{\Dop[#1]}

\newcommand{\diffker}[1][j]{\op{K}^{#1}}
\newcommand{\diffkeru}{\op{K}}

\newcommand{\bbR}{\mathbb{R}}

\newcommand{\eps}{\varepsilon}
\newcommand{\half}{\tfrac{1}{2}}
\newcommand{\erfc}{\mathrm{erfc}}

\newsiamremark{remark}{Remark}
\crefname{enumi}{condition}{conditions}

\title{Integral equation methods for the heat equation in stationary and moving geometries}
\headers{The heat equation in moving geometries}{J. Wang, L. Greengard, and S. Jiang}

\author{
  Jun Wang\thanks{Yau Mathematical Sciences Center, Tsinghua University, Beijing 100084, China.
  Email: \texttt{jwang2020@tsinghua.edu.cn}.}
  \and
  Leslie Greengard\thanks{Center for Computational Mathematics, Flatiron Institute, Simons Foundation,
  New York, NY 10010, and Courant Institute School of Mathematics, Computing, and Data Science,
  New York University, New York, NY 10012.
  Email: \texttt{lgreengard@flatironinstitute.org}.}
  \and
  Shidong Jiang\thanks{Center for Computational Mathematics, Flatiron Institute, Simons Foundation,
  New York, NY 10010. Email: \texttt{sjiang@flatironinstitute.org}.}
}

\makeatletter
\def\maketag@@@#1{\hbox{\m@th\normalfont\normalsize#1}}
\makeatother

\begin{document}
\maketitle

\begin{abstract}
We present an efficient, high-order accurate solver for the 
heat equation in complicated stationary or moving geometries.
For a stationary boundary with $N_\Gamma$ discretization points and a tolerance $\eps$,
the solution is resolved on $O(N_\Gamma \log^2(1/\eps))$ volume grid points,
so that the cost of the method over $N_T$ time steps is optimal, of the order $O(N_T N_\Gamma)$;
we observe the same scaling for moving boundaries.
The method is based on parabolic potential theory and requires (a)
fast algorithms, (b) high-order accurate quadratures 
for singular and weakly singular integrals over space-time domains 
and (c) the ability to carry out robust automatic mesh refinement and coarsening.
We address each of these tasks and illustrate the performance of 
the approach in two space dimensions.
\end{abstract}



\section{Introduction}
\label{sec:intro}

In this paper, we consider the solution of the 
homogeneous heat equation in a moving two-dimensional domain
$\domt \subset \bbR^2$,
\begin{equation}\label{eq:heatpde}
\begin{split}
   u_t(\x, t) &= \Delta u(\x, t),
   \quad (\x, t) \in \spt := \bigcup_{t \in [0,T]} \domt \times \{t\}, \\
u(\x,0) &= u_0(\x),
\end{split}
\end{equation}
subject to Dirichlet, Neumann, or Robin conditions on the moving
boundary $\bdyt = \partial\domt$.  This is a critical task in
Stefan-type free-boundary problems, dendritic crystal growth, the
dissolution of solids, heat transfer, and diffusion processes in
biophysics and chemical engineering.

In previous work \cite{jiang2025arxiv5},
we addressed equations of the form
\begin{equation} \label{heatforce}
u_{t}(\x,t) = \Delta u(\x,t)+F(u,\x,t),
\end{equation}
with linear or nonlinear forcing,
but in a periodic box without physical boundaries, applied to
systems of semilinear diffusion problems and
coupled diffusion-dominated systems such as the incompressible Navier--Stokes equations 
at modest Reynolds number.
Here, we focus on the algorithmic issues that arise in using 
boundary integral methods for the homogeneous case \eqref{eq:heatpde}.

\begin{remark}
For the sake of concreteness, we will use the language of heat flow and refer 
to the function $u(\x,t)$ as a temperature field.
\end{remark}

There are several advantages to using a
boundary integral equation (BIE) formulation for \cref{eq:heatpde}.
First, the only unknown is a density on the boundary $\bdyt$, reducing the
dimensionality of the problem. Second,
the resulting BIEs are Volterra equations of the
second kind and, as shown in \cite{jiang2019paa}, can be both
unconditionally stable and explicit. Third, it is straightforward to obtain high-order
accuracy. To be practical, however, two technical obstacles need to be overcome:
the cost of evaluating nonlocal layer heat potentials and the 
quadrature issues that arise because of the short-time singularity of the heat kernel.
See \cite{huang2006jcp} and \cite{veerapaneni2007sisc}
for a discussion of fast integral equation methods in the one-dimensional setting.
For background material on parabolic potential theory, we refer the reader to
\cite{costabel,friedman1964,guenther1988,pogorzelski}.

By way of contrast, we note that standard
finite difference and finite element methods
evolve the solution at successive time steps over the entire domain,
using a local 
approximation of the partial differential equation (PDE)
\eqref{eq:heatpde} or \eqref{heatforce} itself. 
The literature on such approaches is vast and we do not seek to review it here,
except to point out that
explicit marching schemes have severe stability restrictions on the time step.
Thus, for efficiency and robustness, it is typical to resort to implicit marching,
which requires the solution of a large, sparse linear system of equations at each time step.
(In general, the stability constraint takes the form
$\dt=O(h^2)$, where $h$ is the smallest spacing in the
spatial discretization.)

The paper is organized as follows:
the background material on potential theory is provided in 
\cref{sec:prelim}.
Following the presentation in \cite{jiang2019arxiv}, 
in \cref{sec:fourpiece} 
we decompose layer heat potentials 
into four parts: the history, bootstrap, local, and asymptotic parts.
The treatment of the history part relies on the adaptive fast Gauss transform (FGT) of
\cite{jiang2024sirev} and the automatic refinement/coarsening strategy
of \cite{jiang2025arxiv5}.
The use of asymptotics was
originally proposed in \cite{greengard1990cpam} and further developed and analyzed
in \cite{li09,strain1992jcp,wang2019acom}. 
\Cref{sec:asymp} contains derivations of the asymptotic expansions on and off the
boundary in both the stationary and moving settings.
As for the bootstrap and local parts, there have been significant changes 
made to the approach presented in \cite{jiang2019arxiv}, which relied only on 
the fast Gauss transform.
In \cref{sec:loc}, we show how to treat the local part efficiently and robustly
via product integration on a sequence of dyadically refined time intervals,
first in the stationary case and
then for moving boundaries, motivated by the use of dyadic refinement in evaluating 
harmonic layer potentials in \cite{jiang2024arxiv2}.
The bootstrap part is similar and described in 
\cref{sec:boot}, together with the adaptive volume grid on which it is resolved.
The evolution of the history part on that grid is discussed in 
\cref{sec:hist}.
The full numerical method for the Dirichlet problem is presented in 
\cref{sec:march}, assembling the four layer potential components into a high-order marching
scheme.  \Cref{sec:results} presents some numerical examples and we discuss avenues for 
further research in \cref{sec:conclusions}.

\section{Mathematical formulation}
\label{sec:prelim}

Let $\domt \subset \bbR^2$ be a moving domain with $C^2$ boundary
$\bdyt = \partial\domt$, either the bounded region enclosed by a
closed curve (the interior problem) or the region outside one or more
closed curves (the exterior problem, posed in a periodic box in
\cref{sec:barnett}).  When $\bdyt$ has several components, each
is described as below and the layer potentials of
\cref{sec:prelim-pot} are sums over the components.  We
assume that each component is positively oriented and
parametrized by $\theta \mapsto \y(\theta, t)$,
$\theta \in [0, 2\pi)$, with
$|\partial_\theta\y|>0$.  For each $\y\in\bdyt$, let $\nor[\y]$
denote the unit normal pointing out of the region enclosed by the
component containing $\y$, and $\tng[\y]$ the unit tangent in
the direction of increasing $\theta$.  In Cartesian components
$\y=(y_1,y_2)$, with
$\partial_\theta = \partial/\partial\theta$ and
$\partial_\theta^2 = \partial^2/\partial\theta^2$,
we let
\begin{equation}\label{eq:param-derivs}
   \partial_\theta\y =
   (\partial_\theta y_1(\theta,t),\partial_\theta y_2(\theta,t)),
   \qquad
   \tng = \frac{\partial_\theta\y}{|\partial_\theta\y|},
   \qquad
   \nor = \frac{(\partial_\theta y_2,\,-\partial_\theta y_1)}{|\partial_\theta\y|},
\end{equation}
from which the (signed) curvature is given by
\begin{equation}\label{eq:curv-def}
   \curv(\y, t)
   = \frac{(\partial_\theta y_1)(\partial_\theta^2 y_2)
         - (\partial_\theta y_2)(\partial_\theta^2 y_1)}
          {|\partial_\theta\y|^3}.
\end{equation}
With this convention, the curvature is positive with 
$\curv=1/R$ for a disk of radius $R$ and satisfies the Frenet--Serret relations
\begin{equation}
\label{frenet}
\partial_s\tng=-\curv\,\nor, \quad  \partial_s\nor=+\curv\,\tng,
\end{equation}
where $s$ denotes arclength.

We denote the boundary velocity at $\y(\theta,t)$ by 
$\dot\y(\theta,t):=\partial_t\y(\theta,t)$, with normal and tangential
components
\begin{equation}\label{eq:vel-def}
   \veln(\y, t) := \dot\y \cdot \nor[\y], \qquad
   \velt(\y, t) := \dot\y \cdot \tng[\y].
\end{equation}

In the linear case, we seek $u:\spt\to\bbR$ solving
\begin{equation}\label{eq:heat-bvp}
   \begin{aligned}
   u_t &= \Delta u + q(\x, t), & (\x, t) \in \spt, \\
   u(\x, 0) &= u_0(\x), & \x \in \overline{\domt[0]}, \\
   B[u](\y, t) &= f(\y, t), & (\y, t) \in \bdyspt,
   \end{aligned}
\end{equation}
where $\bdyspt := \bigcup_{t \in [0,T]} \bdyt \times \{t\}$ and, for the
Dirichlet case, $B[u]=u$. For the Neumann case,
$B[u]=\partial_{\nor}u$ and for the Robin case,
$B[u]=\partial_{\nor}u+\alpha u$ with a given function $\alpha$.
In the exterior problem, $\nor$ points into $\domt$.
The data $(u_0,q,f)$ are assumed to be continuous and compatible at $t=0$.

\subsection{The heat kernel and layer heat potentials}
\label{sec:prelim-pot}

The free-space Green's function for the 2D heat equation is
\begin{equation}\label{eq:heatker}
   \Gheat(\x, t) = \frac{1}{4\pi t}\, e^{-\|\x\|^2/(4t)}, \qquad t > 0,
\end{equation}
satisfying the semigroup identity
\begin{equation}\label{eq:semigroup}
   \Gheat(\x - \y, \mytau+t) = \int_{\bbR^2} \Gheat(\x - \z, \mytau)\,
        \Gheat(\z - \y, t)\, d\z, \qquad \mytau, t > 0.
\end{equation}
For data $u_0(\x)$, extended smoothly to $\bbR^2$, the initial potential is defined by
\begin{equation}\label{eq:initial-potential}
\Iop[u_0](\x, t) = \int_{\bbR^2} \Gheat(\x - \y, t)\,u_0(\y)\,d\y.
\end{equation}
For a volumetric source $q$, defined on the moving space-time cylinder
$\spt$, the volume heat potential is given by
\begin{equation}\label{eq:volume-potential}
   \Vop[q](\x,t)
   =
   \int_0^t\int_{\domt[\mytau]}
   \Gheat(\x-\y,t-\mytau)\,q(\y,\mytau)\,d\y\,d\mytau .
\end{equation}
For densities $\sig, \mux$ continuous on the space-time boundary
$\bdyspt$, the single and double layer heat potentials (abbreviated SLP and DLP) are
given by
\begin{align}
\label{eq:slp}
\SLP{\sig}(\x, t) &=
   \int_0^t \int_{\bdyt[\mytau]} \Gheat(\x - \y, t - \mytau)\, \sig(\y, \mytau)\, ds_\y\, d\mytau,
\\[2pt]
\label{eq:dlp}
\DLP{\mux}(\x, t) &=
   \int_0^t \int_{\bdyt[\mytau]}
     \frac{\partial}{\partial \nor[\y]} \Gheat(\x - \y, t - \mytau)\,
     \mux(\y, \mytau)\, ds_\y\, d\mytau.
\end{align}
The spatial integration in \eqref{eq:slp} and \eqref{eq:dlp}
is over the boundary $\bdyt[\mytau]$ at all earlier
({\em historical}) times $\mytau$. 
When the boundary is in motion, with a slight abuse of notation,
$\nor[\y]$ in \cref{eq:dlp} refers to the
normal to $\bdyt[\mytau]$ at $\y$.  Both of the {layer potentials}
satisfy the homogeneous heat equation away from $\bdyspt$, vanish
identically within the domain at $t = 0$, and exhibit the standard jump relations
stated in the following lemma \cite{friedman1964,guenther1988,pogorzelski},
in which $\xz^-$ ($\xz^+$) denotes approach to $\xz$ from inside (outside)
the region enclosed by the component of $\bdyt$ containing $\xz$.

\begin{lemma}[Jump relations]
\label{lem:jump}
For continuous $\sig$ and $\mux$ on $\bdyspt$, $\xz \in \bdyt$, and
$t > 0$,
\begin{align}
\lim_{\x \to \xz^\pm}\partial_{\nor[\xz]}\SLP{\sig}(\x, t)
   &= \mp\tfrac12 \sig(\xz, t) + \partial_{\nor[\xz]}\SLP{\sig}(\xz, t),
\label{eq:jump-sn}
\\
\lim_{\x \to \xz^\pm}\DLP{\mux}(\x, t)
   &= \pm\tfrac12 \mux(\xz, t) + \DLP{\mux}(\xz, t).
\label{eq:jump-d}
\end{align}
\end{lemma}

\begin{remark}
When the evaluation point of a layer potential is located on the boundary itself,
the integrals are weakly singular and, for a $C^2$ boundary, exist as improper integrals. That is the case,
for example, for $\partial_{\nor[\xz]}\SLP{\sig}(\xz, t)$ and $\DLP{\mux}(\xz, t)$ in
\eqref{eq:jump-sn} and \eqref{eq:jump-d}.
\end{remark}

\subsection{Boundary integral equations}
\label{sec:bie}

Before developing our integral equation methods in more detail,
it is worth noting that, in the linear case, the resulting boundary value 
problem that needs to be solved is the same for the homogeneous PDE
\eqref{eq:heatpde} with zero initial data and for the forced heat equation,
albeit with a different right-hand side.
To see this, define the particular solution $u_p$ by
\begin{equation}\label{eq:up-def} u_p(\x,t) = \Iop[u_0](\x, t) + \Vop[q](\x,t),  \end{equation}
and let $u_h(\x,t) = u(\x,t) - u_p(\x,t)$.
Then $u_h(\x,t)$ satisfies the homogeneous heat equation with zero initial data.
For Dirichlet, Neumann and Robin problems,
the corresponding boundary data for determining $u_h(\x,t)$ 
are $f(\y,t) - u_p(\y,t)$,
$f(\y,t) - \partial_{\nor} u_p(\y,t)$, and
$f(\y,t)-\partial_{\nor} u_p(\y,t) - \alpha u_p(\y,t)$, respectively.
The various modified right-hand sides can be evaluated using 
existing methods \cite{jiang2019arxiv,jiang2025arxiv5}.

Thus, we may concentrate on the solution of the homogeneous problem, where
$q(\x, t) = 0$, $u_0(\x) = 0$, without loss of generality.
We do assume, however, that the boundary data are compatible.
That is, the boundary data are zero at the initial time.
For the Dirichlet problem, with $u_0$ extended smoothly as in
\eqref{eq:initial-potential}, the modified data $f-u_p$ for $u_h$ satisfy this
condition so long as $f(\y,0)=u_0(\y)$.
The $K$th-order schemes of \cref{sec:march} also require
$f(\y,t)-u_p(\y,t)=O(t^K)$ as $t\to0$. Otherwise, the density is in general
not $K$ times differentiable in time at $t=0$.

For each boundary value problem,
the solution can be represented by suitable layer potentials with an unknown density 
restricted to the space-time boundary itself. 
Integral representations are not unique. They can, for example, be derived
by the application of Green's identity (so-called ``direct methods''), 
where the unknown is either the solution $u$ or its normal derivative 
on the boundary. 
As in \cite{jiang2019arxiv}, we
choose to use the more flexible ``indirect'' approach, where the density 
does not have a simple physical interpretation. This leads to well-conditioned integral equations 
for all boundary value problems of interest. (The direct approach does not naturally 
lead to a well-conditioned equation for the Dirichlet problem.)

For the interior Dirichlet problem, $u = f$ on $\bdyt$, the classical
approach is to represent the solution as a double layer potential,
$u(\x, t) = \DLP{\mux}(\x, t)$.  Taking the limit
$\x \to \xz \in \bdyt$ from the interior and using \cref{eq:jump-d},
we obtain the second-kind Volterra integral equation
\begin{equation}\label{eq:bie-dir}
   \half\,\mux(\xz, t) - \DLP{\mux}(\xz, t) = -f(\xz, t),
   \quad (\xz, t) \in \bdyspt.
\end{equation}
For the exterior Dirichlet problem, the limit from the exterior gives
instead $\half\,\mux(\xz, t) + \DLP{\mux}(\xz, t) = f(\xz, t)$.

For the interior Robin problem, $\partial_{\nor} u + \alpha u = f$
on $\bdyt$, we represent the solution as a single layer potential,
$u(\x, t) = \SLP{\sig}(\x, t)$.
Taking the limit $\x \to \xz \in \bdyt$ from
the interior and using \cref{eq:jump-sn}, we obtain
\begin{equation}\label{eq:bie-rob}
   \half\,\sig(\xz, t) +
   \bigl(\partial_{\nor[\xz]} + \alpha(\xz)\bigr)\SLP{\sig}(\xz, t) = f(\xz, t).
\end{equation}

Letting $\alpha=0$, we obtain the equation for the interior Neumann
problem, $\partial_{\nor} u = f$ on $\bdyt$:
\begin{equation}\label{eq:bie-neu}
   \half\,\sig(\xz, t) + \partial_{\nor[\xz]}\SLP{\sig}(\xz, t) = f(\xz, t).
\end{equation}

Existence, uniqueness and well-posedness for all of these integral equations can be established
by a fixed point argument, the analog of Picard iteration for systems of ordinary
differential equations 
\cite{friedman1964,pogorzelski,jiang2019arxiv}.

\section{Splitting heat potentials in time}
\label{sec:fourpiece}

A standard tool in the analysis of heat potentials is the introduction
of a cutoff parameter $\dcut$ that separates the interval 
$[0,t]$ into two parts: a {\em smooth} part, 
covering the subinterval $\mytau \in [0,t-\dcut]$, and a
{\em singular} part,
covering the most recent subinterval $\mytau \in [t-\dcut,t]$.
The singular part is short-ranged in both space and time, but
nonsmooth.
The smooth part, on the other hand, is nonlocal in space and time.
More precisely, and limiting our attention to the single layer potential, suppose we let
\begin{align}
\label{eq:S-smooth}
\Sop_{\rm smooth}[\sig](\x, t) &= \int_0^{t - \dcut}
                       \int_{\bdyt[\mytau]} \Gheat(\x - \y, t - \mytau)\, \sig\, ds_\y\, d\mytau,
 \\
\label{eq:S-singular}
\Sop_{\rm singular}[\sig](\x, t) &= \int_{t - \dcut}^{t}
                       \int_{\bdyt[\mytau]} \Gheat(\x - \y, t - \mytau)\, \sig\, ds_\y\, d\mytau.
\end{align}
Then, the temperature field induced by the smooth part 
$\Sop_{\rm smooth}[\sig]$
is infinitely differentiable at time $t$.
It is the cost of evaluating such
potentials at every time step that has hampered their use in 
practice.
With $N_T$ time steps and $N_\Gamma$ points on the boundary, a naive
method would require $O(N_T^2 N_\Gamma^2)$ work.

Over the past several decades, a variety of algorithms 
have been introduced to address this issue, 
reducing the cost to as little as $O(N_T N_\Gamma)$ work,
including 
Fourier-based methods \cite{greengard2000acha,greengard1990cpam,ibanez2002,sethianstrain},
finite-difference-based methods \cite{brattkus1992siap}, 
fast-multipole-based methods 
\cite{MESSNER201415} and hierarchical Chebyshev approximation in space-time
\cite{tausch07}. 
For a detailed review, see \cite{jiang2019arxiv}.
At the present time, the most efficient scheme for evolving the
smooth part appears to be based on the semigroup identity
\eqref{eq:semigroup} and the adaptive FGT of \cite{jiang2024sirev}.
This approach is described in some detail in \cref{sec:hist} and, for volumetric problems,
in \cite{jiang2025arxiv5}.
For reasons that will be clear shortly,
it is convenient to separate the smooth part into
two components:
the integral over the time
interval $[0,t-2\dcut]$ and the integral over the time interval 
$[t-2\dcut,t-\dcut]$.
We will refer to the first of these as the {\em history} part,
and to the second
as the {\em bootstrap} part.
This will permit us to resolve the history part with an adaptive
spatial grid without excessive refinement near the boundary
(in \cref{sec:boot} and \cref{sec:hist}).

As for the singular part $\Sop_{\rm singular}[\sig]$,
in the original splitting approach of 
\cite{greengard1990cpam}, it was proposed to treat this using
asymptotic methods. 
The accuracy of the asymptotic approximation, however, depends on the parameter $\dcut$,
and reducing the error by shrinking $\dcut$ leads to an 
increase in the cost of computing the history part.
This motivated the development of methods which further split the 
singular part
into two subintervals: $[t-\dcut,t-\dast]$ and $[t-\dast,t]$. 
The interval $[t-\dcut,t-\dast]$ can be treated by 
carefully designed quadrature rules in time, combined
with spatially localized but smooth quadratures
in space. The parameter
$\dast$ is chosen so that the asymptotic approximation of the 
space-time integral over $[t-\dast,t]$ is obtained 
to the desired tolerance $\eps$ \cite{wang2019acom,jiang2019arxiv}.
In practice, it will be convenient to choose $\dcut = \dt$, where $\dt$ is
the time step taken by our numerical method, and to set
\begin{equation}\label{eq:dast-refinement}
   \dast := \frac{\dcut}{4^{\Jref}}
\end{equation}
for some integer $\Jref \ge 1$,
following the treatment for the elliptic case in \cite{jiang2024arxiv2}.
We will refer to $\Jref$ as the number of {\em dyadic refinements} in the numerical 
scheme.

\begin{remark}
Throughout the present paper the cutoff parameter
will be coupled to the spacing $\dx$ of the boundary nodes by
\begin{equation}\label{eq:parabolic-cfl}
   c_0\,\dx^2 \le \dcut \le c_1\,\dx^2,
\end{equation}
where $c_0\le c_1$ are positive constants independent of $\dx$.
The difficulty with 
letting $\dcut\ll\dx^2$ is that the diffusion length scale is not
resolved by the spatial discretization and the most efficient asymptotic
approach begins to resemble explicit marching schemes for the PDE itself.
The various statements below about convergence
and complexity are stated under the assumption
\cref{eq:parabolic-cfl}.
There are no fundamental difficulties in letting $\dcut \gg \dx^2$, as
the spatial grid resolving the history part can be even coarser.
However, the algorithm for computing the local part would have to change to remain
efficient.
\end{remark}

\begin{remark} \label{stabrmk}
The condition \eqref{eq:parabolic-cfl}
is not a stability requirement. In fact, it is shown in
\cite{jiang2019paa} that, with the spatial integrals computed exactly,
forward Euler marching for the Dirichlet problem is {\em unconditionally
stable} in the maximum norm on any stationary, bounded, convex domain in
$\mathbb{R}^d$ with $C^1$ boundary.
The proof uses the fact that the double layer heat kernel does not
change sign on a convex boundary.
Numerical experiments suggest that the method is more broadly stable,
including for smooth, nonconvex domains, but this remains to be shown.
\end{remark}

Our numerical scheme is based on decomposing heat potentials into
the four parts described above.
For the single layer potential, we let
\begin{equation}\label{eq:Sdecomp}
   \SLP{\sig}(\x, t) = \pcSH[\sig](\x, t) + \pcSB[\sig](\x, t)
                     + \pcSL[\sig](\x, t) + \pcSA[\sig](\x, t),
\end{equation}
where
{\allowdisplaybreaks
\begin{align}
\label{eq:SH-def}
\pcSH[\sig](\x, t) &= \int_0^{t - 2\dcut}
                       \int_{\bdyt[\mytau]} \Gheat(\x - \y, t - \mytau)\, \sig(\y,\mytau)\, ds_\y\, d\mytau,
& \text{(history)} \\
\label{eq:SB-def}
\pcSB[\sig](\x, t) &= \int_{t - 2\dcut}^{t - \dcut}
                       \int_{\bdyt[\mytau]} \Gheat(\x - \y, t - \mytau)\, \sig(\y,\mytau)\, ds_\y\, d\mytau,
& \text{(bootstrap)} \\
\label{eq:SL-def}
\pcSL[\sig](\x, t) &= \int_{t - \dcut}^{t - \dast}
                       \int_{\bdyt[\mytau]} \Gheat(\x - \y, t - \mytau)\, \sig(\y,\mytau)\, ds_\y\, d\mytau,
& \text{(local)} \\
\label{eq:SA-def}
\pcSA[\sig](\x, t) &= \int_{t - \dast}^{t}
                       \int_{\bdyt[\mytau]} \Gheat(\x - \y, t - \mytau)\, \sig(\y,\mytau)\, ds_\y\, d\mytau,
& \text{(asymptotic)}
\end{align}}%
and $\sig(\y,\mytau)=0$ for $\mytau<0$.
The double layer potential is
split in the same way, with $\sig \to \mux$ and $\Gheat$
replaced by $\partial_{\nor[\y]}\Gheat$. We denote its components by
$\pcDH$, $\pcDB$, $\pcDL$, $\pcDA$.

Each part is handled by a different algorithm, summarized in
\cref{tab:fourpiece}.  The asymptotic part covers a time interval
of length $\dast$, over which the
heat kernel is highly singular but 
closed-form expressions can be derived for local polynomial approximations
of the curve and density.
In order to evaluate the local part accurately,
we use product integration in time to construct {\em difference kernels}
on a succession of $J$ dyadic refinement levels.
Each of these kernels is smooth and short-ranged,
permitting evaluation by standard Gauss--Legendre quadrature.
The evaluation of the bootstrap part 
is critical to the performance of the overall algorithm; it is the stage
where the field induced by the layer potential density $\sigma$ or $\mu$
is mapped to its value on a suitably constructed adaptive grid, refined
near the boundary and coarsened away from it.
The fact that a time interval of at least $\dcut$ has elapsed
enforces smoothness on the temperature field, so that, for a stationary
boundary, it can be resolved
on a grid with $O(N_\Gamma\log^2(1/\eps))$ volume grid points (see \cref{sec:optgrid}).
The history part is propagated in time by convolution with the heat kernel
(using the fast Gauss transform).

\begin{table}[!htbp]
\centering
\caption{The four components of layer heat potentials and the
algorithms for each.}
\label{tab:fourpiece}
\begin{tabular}{@{}>{\raggedright\arraybackslash}p{0.28\linewidth}
                >{\raggedright\arraybackslash}p{0.17\linewidth}
                >{\raggedright\arraybackslash}p{0.46\linewidth}@{}}
\hline
Component & Time interval & Algorithm \\
\hline
Asymptotic ($\pcSA$, $\pcDA$) & $[t - \dast, t]$ &
determine the closest point on the boundary,
evaluate analytic expression (\cref{sec:asymp}) \\
Local ($\pcSL$, $\pcDL$) & $[t - \dcut, t - \dast]$ &
direct quadrature, multilevel product integration in time (\cref{sec:loc}) \\
Bootstrap ($\pcSB$, $\pcDB$) & $[t - 2\dcut, t - \dcut]$ &
direct quadrature, one-step product integration in time (\cref{sec:boot}) \\
History ($\pcSH$, $\pcDH$) & $[0, t - 2\dcut]$ &
adaptive FGT (\cref{sec:hist}) \\
\hline
\end{tabular}
\end{table}

For a stationary boundary with a fixed time step $\dt = \dcut$,
the adaptive volume grid does not need to change, so that sparse matrices 
can be precomputed corresponding to evaluation of the 
local and bootstrap parts.
Likewise, for the history part, the FGT operates on the 
same adaptive tree, so that the overhead of building
the tree can be omitted at each time step.
Both provide nontrivial performance accelerations.
For a moving boundary, the spatial data structure and the 
local and bootstrap parts need to be 
rebuilt at every time step, resulting in a more complex algorithm.
Its cost per time step is observed to grow linearly with $N_\Gamma$, but with a larger constant.

\section{Asymptotic expansions for stationary and moving boundaries}
\label{sec:asymp}

While there are multiple ways of evaluating the
asymptotic parts of layer heat potentials
$\pcSA[\sig]$, $\pcDA[\mux]$, obtaining
analytic expansions in terms of the small parameter $\dast$
avoids the need for resolving the singular heat kernel itself.
Such expansions have been described previously in the literature 
\cite{jiang2024arxiv2,greengard1990cpam,li09,strain1994sisc,wang2019acom}.
Here, we provide expansions of the order
$O(\dast^{5/2})$ for the SLP on the boundary and $O(\dast^{2})$ off it,
and $O(\dast^{3/2})$ for the DLP, in terms of
the boundary curvature $\curv$, the boundary
velocity $(\veln,\velt)$, and the density.

\begin{figure}
\centerline{\includegraphics[width=0.9\linewidth]{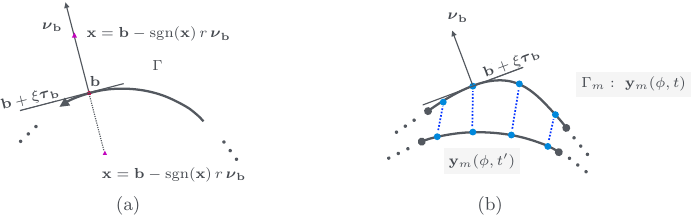}}
\caption{
(a) A point $\bb \in \Gamma$ and an off-boundary target point $\x$.
$\nor[\bb]$ denotes the unit normal at $\bb$ and
$\tng[\bb]$ the unit tangent vector. The tangent line at $\bb$ is given by
$\bb + \xi \tng[\bb]$. For the target point $\x$,
$r$ denotes its distance to the closest point $\bb$.
In order to provide analytic expressions for the asymptotic parts that are
valid both in the domain interior and exterior, we define $\sgnx r$ to be
the {\em signed distance}.
(b) When the boundary is in motion, the $m$th curved segment of the boundary,
denoted by $\Gamma_m$, is assumed to be parametrized by $\y_m(\phi,t)$
for $\phi \in [-1,1]$.
At an earlier time $\mytau$,
the $m$th segment is given by $\y_m(\phi,\mytau)$.
\label{fig:geom}
}
\end{figure}

\subsection{The local coordinate system}
\label{sec:localcoords}
For a target $\x \in \bbR^2$, we let $\bb$ be the closest point on the boundary $\bdyt$ 
at time $t$. The signed distance function is defined as
$\sgnx r$, where $r = \|\x - \bb\|$, with $\sgnx = +1$ if $\x$ lies inside
the region enclosed by the component of $\bdyt$ containing $\bb$, $\sgnx = -1$ if it lies outside, and $\sgnx = 0$ if it is
on $\bdyt$ (see \Cref{fig:geom}). 
Thus, $\x =  \bb - \sgnx \, r \, \nor[\bb]$.

Suppose now that we rotate and translate the coordinate system so that
$\bb$ is at the origin and the tangent
line to $\bdyt$ is defined as the $\xi$-axis with positive tangent
$\tng[\bb] = \hat\xi$, and the second axis points along $-\nor[\bb]$, into the
region enclosed by the component of $\bdyt$ containing $\bb$.

We measure $\xi$ from an origin that moves along the tangent line with
the tangential velocity $\velt$ of $\bb$. The boundary curve at time
$\mytau$ is then given by
\begin{align}
 y_1(\xi,\mytau) &=
 \xi + (\mytau - t) \velt, \nonumber \\
 y_2(\xi,\mytau) &= \tfrac{1}{2}\curv\,\xi^2 - (\mytau - t) \veln
    + O(\xi^3) + O\bigl(|\mytau - t|\,(|\xi| + |\mytau - t|)\bigr), \label{eq:gamma-taylor}
\end{align}
where $\curv=\curv(\bb,t)$ is the curvature of $\bdyt$ at $\bb$.
Likewise, we expand the 
density along the boundary in the form
\begin{equation}\label{eq:sig-taylor}
   \sig(\xi, \mytau) = \sig_\bb + \sig'_\bb \xi
               + \tfrac{1}{2}\sig''_\bb \xi^2 
             + (\mytau - t)\,\partial_t \sig_\bb +  O((\mytau - t)^2) 
+ \cdots,
\end{equation}
where $\sig_\bb = \sigma(0,t)$,
primes denote tangential derivatives in the positive arclength
direction, and $\partial_t \sig_\bb$ is the time derivative of the density at time $t$
following the motion of $\bb$.  The expansions below depend on
$\sig'_\bb$, $\sig''_\bb$, $\partial_t\sig_\bb$ and $\velt$ only through the combination
$\sig''_\bb-\partial_t\sig_\bb+\velt\,\sig'_\bb$, which does not depend on
how the points of the boundary are labeled.
Finally, we introduce the scaled distance
\begin{equation}\label{eq:c-def}
   c := \sqrt{\frac{\rdist^2}{\dast}}.
\end{equation}

\subsection{The single layer heat potential}
\label{sec:SA}

Following \cite{jiang2024arxiv2,greengard1990cpam,li09,wang2019acom}, we 
use the exponential decay of the heat kernel to compute the 
integral over the boundary as an integral over the tangent line
with a polynomial approximation of the curve.
Using the change of variables $s = (t-\mytau)$, we may write
\begin{align}\label{eq:SA-uz-form}
\pcSA[\sig](\x, t) &\approx \frac{1}{4\pi}
\int_0^{\dast}\!\!\int_{-\infty}^{\infty}
   \frac{e^{-(\xi^2 - 2\xi\velt s  + s^2\velt^2)/(4s)}\,
   e^{-(\sgnx r - y_2(\xi,t-s))^2/(4s)}}{s}
   \\
   &\quad \times \sig(\xi,t-s)\, \sqrt{1 + 
\Bigl( \frac{\partial y_2}{\partial \xi}(\xi, t-s) \Bigr)^2   } \, d\xi\, ds.
\nonumber
\end{align}
Using \cref{eq:SA-uz-form} and the approximations
\eqref{eq:gamma-taylor},
\eqref{eq:sig-taylor},
we obtain the following theorems.  For the proofs, we set
$t-\mytau=\dast u$ and $\xi=\sqrt{\dast u}\,\eta$, so that the target
lies at height $\sgnx\,c\sqrt{\dast}$, expand the integrand in powers of
$\sqrt{\dast}$ with $u$, $\eta$, and $c$ fixed, and integrate term by
term.  The integrals in $\eta$ are moments of $e^{-\eta^2/4}$, and the
integrals in $u$ are of the form $\int_0^1 u^{n/2}e^{-c^2/(4u)}\,du$ with $n$ odd.
Integration by parts expresses them in terms of $e^{-c^2/4}$ and
$\sqrt\pi\,\erfc(c/2)$, with coefficients that are polynomials in $c$
(and $1/c$ for $n=-3$, which occurs only multiplied by a power of $c$).

\begin{theorem}[Asymptotic expansion for the SLP on the boundary]
\label{thm:SA-onsurf}
\cite{jiang2024arxiv2,greengard1990cpam,li09,strain1994sisc,wang2019acom}
Let $\bb \in \bdyt$, and suppose $\bdyt[\mytau]$ and $\sig$ are four
times continuously differentiable in a neighborhood of $\bb$ and
$t$.  Then, using the notation above,
\begin{equation}\label{eq:SA-onsurf}
\begin{aligned}
\pcSA[\sig](\bb, t)
&= \sqrt{\frac{\dast}{\pi}}\!\left[
     \sig_\bb
     + \frac{\dast}{12}
       \bigl(\curv^2 - 2\,\curv\,\veln - \veln^2\bigr)\sig_\bb
     \right.\\
&\quad\left.
     + \frac{\dast}{3}
       \bigl(\sig_\bb'' - \partial_t \sig_\bb + \velt\,\sig_\bb' \bigr)
   \right]
   + O(\dast^{5/2}).
\end{aligned}
\end{equation}
\end{theorem}

\begin{theorem}[Asymptotic expansion for the SLP off the boundary]
\label{thm:SA-offsurf}
Under the hypotheses of \cref{thm:SA-onsurf}, let $\x \in \bbR^2$,
with closest point $\bb$ and $c$ as in \eqref{eq:c-def},
and let $\sgnx = \pm1$ be as in \cref{sec:localcoords}.
Then
\begin{equation}\label{eq:SA-offsurf}
\pcSA[\sig](\x, t) =
   e^{-c^2/4}\sqrt{\dast/\pi}\,\mathcal{A}_e(c, \dast)
   + \erfc(c/2)\sqrt{\dast}\,\mathcal{A}_r(c, \dast)
   + O(\dast^{2}),
\end{equation}
where
\begin{align}
\mathcal{A}_e(c, \dast) &=
   \sig_\bb
   + \dast\bigl(\sig_\bb''/3 - \partial_t \sig_\bb/3 + \velt\,\sig_\bb'/3\bigr)
   + \dast\sig_\bb\bigl(\curv^2 - 2\curv\veln - \veln^2\bigr)/12 \nonumber \\
& \quad - c^2\dast\bigl(\sig_\bb''/6 - \partial_t \sig_\bb/6 + \velt\,\sig_\bb'/6\bigr)
   + c^2\dast\sig_\bb\bigl(\curv^2/3 + \veln^2/6 + \curv\veln/3\bigr) \nonumber \\
& \quad + c\,\sgnx\sqrt{\dast}\,\sig_\bb(\curv + \veln)/2, \label{eq:Ae} \\
\mathcal{A}_r(c, \dast) &=
   -c\,\sig_\bb/2
   + c^3\dast\bigl(\sig_\bb''/12 - \partial_t \sig_\bb/12 + \velt\,\sig_\bb'/12\bigr) \nonumber \\
& \quad - c^2\,\sgnx\sqrt{\dast}\,\sig_\bb(\curv + \veln)/4
   - c^3\dast\,\sig_\bb\bigl(\curv^2/6 + \veln^2/12 + \curv\veln/6\bigr). \label{eq:Ar}
\end{align}
\end{theorem}

Both contributions to the layer potential
decay like $e^{-c^2/4}$ as $c \to \infty$, so that
the asymptotic part is exponentially small beyond a tubular neighborhood
of the boundary of width $O(\sqrt{\dast})$.
As $c \to 0$, $e^{-c^2/4}\to 1$, $\erfc(c/2)\to 1$, and
\cref{eq:SA-offsurf} reduces to \cref{eq:SA-onsurf} as $\x$ approaches 
$\bb$ from either side.  The term of order $\dast^2$ omitted in
\cref{eq:SA-offsurf} is odd in $\sgnx\,c$ and vanishes on $\bdyt$, which
is why the expansion on the boundary is one half-order more accurate.
Thus, $\pcSA[\sig]$ is continuous across $\bdyt$ 
(but not continuously differentiable).
The other components of $\SLP{\sig}$, namely
$\pcSH + \pcSB + \pcSL$, are $C^\infty$.

\subsection{The double layer heat potential}
\label{sec:DA}

The double layer potential is treated in an analogous fashion, but 
one must incorporate the factor
$\nor[\y] \cdot (\x - \y)/(2(t - \mytau))$ in the integrand.
The expansions are derived with the same change of variables as for $\pcSA[\sig]$.

\begin{theorem}[Asymptotic expansion for the DLP on the boundary]
\label{thm:DA-onsurf}
Under the hypotheses of \cref{thm:SA-onsurf} (with $\mux$ in place of
$\sig$), the asymptotic part of the double layer potential on $\bdyt$ takes the form
\begin{equation}\label{eq:DA-onsurf}
\pcDA[\mux](\bb, t) = -\sqrt{\frac{\dast}{\pi}}\,\frac{(\curv - \veln)\,\mux_\bb}{2}
                      + O(\dast^{3/2}).
\end{equation}
\end{theorem}

\begin{theorem}[Asymptotic expansion for the DLP off the boundary]
\label{thm:DA-offsurf}
Under the hypotheses of \cref{thm:SA-onsurf} (with $\mux$ in place of
$\sig$), and with $\x$, $c$ and $\sgnx$ as in \cref{thm:SA-offsurf}, 
\begin{equation}\label{eq:DA-offsurf}
\begin{aligned}
\pcDA[\mux](\x, t)
   &= -\sgnx \Bigl[
      \frac{\mux_\bb}{2}\erfc(c/2)
      + \frac{(\veln^2 + 2\veln\curv + 3\curv^2)\mux_\bb}{16}\,c^2\dast\,\erfc(c/2)
   \Bigr] \\
   &\quad - \frac{(\curv + \veln)\mux_\bb}{4}\,c\sqrt{\dast}\,\erfc(c/2) \\
   &\quad + \sqrt{\dast/\pi}\bigl(2\,e^{-c^2/4} - \sqrt\pi\,c\,\erfc(c/2)\bigr) \Bigl[
       -\frac{(\curv - \veln)\mux_\bb}{4} \\
   &\quad
       + \sgnx\,\frac{(3\veln^2 + 2\veln\curv - 3\curv^2)\mux_\bb}{16}\,c\sqrt{\dast} \\
   &\quad
       + \sgnx\,\frac{\partial_t \mux_\bb - \mux_\bb'' - \velt\,\mux_\bb'}{4}\,c\sqrt{\dast}
   \Bigr]
   + O(\dast^{3/2}).
\end{aligned}
\end{equation}
\end{theorem}

It is worth noting that by taking the limit from either side,
one obtains the jump relation for the DLP \cref{eq:jump-d}. 
It is the leading term $-\sgnx\,\mux_\bb\,\erfc(c/2)/2$ that is responsible, 
as all other terms are continuous. As for the SLP,
the contributions $\pcDH + \pcDB + \pcDL$ are all $C^\infty$.

The four expansions agree with a direct quadrature of the integrals
over $[t-\dast,t]$, on and near a translating and expanding ellipse,
with errors that decrease at the stated orders.

\section{The local part: difference kernels and dyadic refinement}
\label{sec:loc}

We turn now to the local parts of layer heat potentials, describing our method 
first for the SLP in stationary domains, expanding on the approach
in \cite{jiang2024arxiv2,li09,wang2019acom}. 
Recall that the need for a separate treatment here is that 
the asymptotic approximation may not be sufficiently accurate for the desired
tolerance if $\dast$ were set to equal $\dcut$. 
To obtain better precision, we refine the 
interval $[t - \dcut, t - \dast]$ dyadically, with
$\Jref$  refinement levels, using product integration in time
combined with high-order quadrature in space. More precisely,
recalling that $\dast = \dcut/4^J$,
we rewrite
\eqref{eq:SL-def} in the form
\begin{equation}
\begin{aligned}
\pcSL[\sig](\x, t) &= \int_{t - \dcut}^{t - \dast}
                       \int_{\bdy} \Gheat(\x - \y, t - \mytau)\, \sig(\y,\mytau)\, ds_\y\, d\mytau
\\
&= \sum_{j=1}^{J} 
\int_{t - \dcut/4^{j-1}}^{t - \dcut/4^j}
     \int_{\bdy} \Gheat(\x - \y, t - \mytau)\, \sig(\y,\mytau)\, ds_\y\, d\mytau.
\label{eq:slpdyadic}
\end{aligned}
\end{equation}
For $K$th-order accuracy, we use the approximation
\begin{align}\label{eq:sig-taylork}
   \sig(\y, \mytau) &= \sig_0(\y) + (t-\mytau) \sig_1(\y) +
               \frac{1}{2} (t-\mytau)^2 \sig_2(\y) + \cdots \\
        &\quad + \tfrac{1}{(K-1)!} (t-\mytau)^{K-1}\,\sig_{K-1}(\y) +  O((t-\mytau)^K) .
\nonumber
\end{align}
Then, interchanging the order of integration, 
\eqref{eq:slpdyadic} takes the form
\begin{align}
\pcSL[\sig](\x, t) &=
\sum_{j=1}^{J}  \Biggl[
  \int_{\bdy} \diffker_0(\x-\y) \, \sigma_0(\y) ds_\y +
  \int_{\bdy} \diffker_1(\x-\y) \, \sigma_1(\y) ds_\y + \cdots  \nonumber \\
 &\quad + \frac{1}{(K-1)!} \int_{\bdy} \diffker_{K-1}(\x-\y) \, \sigma_{K-1}(\y) ds_\y  \Biggr] + 
               O(\dcut^{K+1/2}),
\label{eq:SL-stat-tele}
\end{align}
with 
\begin{equation}\label{eq:diffker}
\diffker_k(\x) = \frac{1}{4 \pi} \int_{t - \dcut/4^{j-1}}^{t - \dcut/4^j}
\frac{e^{- \|\x\|^2/4(t-\mytau)}}{(t-\mytau)} (t-\mytau)^{k} \, d\mytau.
\end{equation}

The kernels $\diffker_k$ in \eqref{eq:diffker} will be referred to as 
\emph{time-order difference kernels} or
\emph{difference kernels}. 
The subscript $k$ refers to the time order and the superscript $j$ to the dyadic
refinement level.

\begin{lemma}[Evaluation of $\diffker_k$]
\label{lem:diffker-scaling}
For any refinement level $j \ge 1$, 
the difference kernel \cref{eq:diffker} has the following
three properties:
\begin{enumerate}[leftmargin=*,label=(\arabic*)]
\item (Smoothness)  $\diffker_k(\x) = \diffker_k(r)$ is $C^\infty$ as a function of 
$r = \|\x\|$.
\item (Range halving)  The $\eps$-range $\{r : |\diffker_k(r)| > \eps\}$
shrinks by at least a factor of $2$ when $j \to j+1$, for any fixed tolerance
$\eps$.
\item (Constant work per refinement level) 
The integral
$\int_{\bdy} \diffker_k(\x-\y) \,\sig_k(\y) \,ds_\y$ 
can be evaluated to a specified precision $\eps$
with a number of quadrature nodes per $\eps$-range of the kernel that is
independent of $j$.
\end{enumerate}
\end{lemma}

\begin{proof}
(1) and (2) follow from the definition.  
For (3), consider the change of
variables $s = (t-\mytau)/\delta_j$, with $\delta_j = \dcut/4^{j-1}$, in \eqref{eq:diffker},
and let us define
\begin{equation}\label{eq:diffkeru}
\diffkeru_k(\tilde{r}) = \frac{1}{4\pi} \int_{1/4}^{1}
e^{- \tilde{r}^2 / 4s}\, s^{k-1}\, ds.
\end{equation}
Then,
$\diffker_k(\x) = \delta_j^k \diffkeru_k(
\| \x\| /\sqrt{\delta_j})$, so that
$\diffkeru_k(\tilde{r})$ is a
universal ($j$-independent) difference kernel for each time
order $k$.
It is easy to verify
that the difference kernel at level $j$ 
with argument $\tilde{r}^2 = \| \x\|^2 /\delta_j$
has the $\eps$-range
$0 \leq \tilde{r}^2 \leq 144$ to sixteen digits of accuracy. 
Suppose now that we wish to convolve the difference kernel with the
layer potential density over an interval centered at the 
point $\bb$. 
As one proceeds from one refinement level to the next 
($j \rightarrow j+1$, $\delta_{j+1} = \delta_j/4$)
the $\eps$-range of the difference kernel shrinks by a factor two, 
while it is becoming
more sharply peaked. From the change of variables 
$ \| \x \| \rightarrow \tilde{r} \sqrt{\delta_j}$,
it is straightforward to see
that the number of quadrature nodes needed
{\em over the $\eps$-range of the kernel} is constant.
\end{proof}

\begin{remark}
Part (3) of \Cref{lem:diffker-scaling} is key to the efficient evaluation of
the local part, permitting as many refinements as needed until $\dast = 
\dcut/4^J$ is sufficiently small for the asymptotic part to satisfy the 
specified precision.
More precisely, suppose that the boundary $\bdyt$ is subdivided into a 
collection of $M$ curved segments $\{ \Gamma_m, \ m = 1,\dots,M \}$,
with $n_{\rm q}$ nodes on each. Let $T(\Gamma_m)$ denote the set of
targets within range of a fixed segment $\Gamma_m$.
At the first refinement level $O(n_{\rm q} \, |T(\Gamma_m)|)$ work is required.
At each refinement level, the number of nodes on $\Gamma_m$ is doubled,
requiring interpolation of the density and curve to the finer grid. The range
of the kernel, however, has shrunk by a factor of 2 as well, so the work 
at refinement level $j$ is $O( (2^j n_{\rm q}) \, |T(\Gamma_m)|/2^j)$, that is, a constant workload
per level. For volumetric targets, the workload decreases even faster. Assuming
a locally uniform distribution, the workload at refinement
level $j$ is $O( (2^j n_{\rm q}) \, |T(\Gamma_m)|/4^j)$.
Asymptotically, it is the cost of
interpolation itself that dominates, requiring 
$O(2^j \, n_{\rm q}^2)$ work.
The need for interpolation, however, begins only at the levels with $\delta_j \approx \dx^2$.
For larger values of $\delta_j$, the kernel is well resolved on the given grid.
\end{remark}

\begin{remark}
\label{rmk:J-rule}
The number of levels $\Jref$ is set by two requirements on
$\dast=\dcut/4^{\Jref}$.  First, the kernel on the last interval must be
concentrated within a fraction of a node spacing of the target, where
the expansions of \cref{sec:asymp} replace the curve and the density
by their local Taylor data: $\dast\le\dx_{\min}^2/64$, with
$\dx_{\min}$ the mean node spacing on the shortest segment $\Gamma_m$.  Second, the
remainder of the expansions must be below the tolerance.  The
expansions \eqref{eq:DA-onsurf} and \eqref{eq:DA-offsurf} proceed in
powers of $\curv\sqrt{\dast}$, and when $\mux$ and $\curv$ vary on the
length scale $1/\curv$ along $\bdyt$ and $\partial_t\mux$ is bounded by a
multiple of $\curv^2|\mux|$, the first omitted terms
are of size $(\curv\sqrt{\dast})^3|\mux|$.  We therefore take the
smallest $\Jref\ge3$ with
\begin{equation}\label{eq:J-rule}
\dast\le\frac{\dx_{\min}^2}{64}, \qquad
\bigl(\curv_{\max}\sqrt{\dast}\bigr)^3\le\eps,
\qquad \curv_{\max}=\max_{\bdyt}|\curv|.
\end{equation}
The second condition dominates at high accuracy and adds
$\frac13\log_2(1/\eps)$ refinement levels. Since it bounds the remainder by
$\eps$ rather than by a power of $\dt$, the orders of convergence in
\cref{sec:hilbert,sec:barnett} are observed only while the errors are above $\eps$.  By the preceding remark, the kernel
evaluations cost the same on every level, while the interpolation to
the $2^j n_{\rm q}$ nodes of level $j$ grows with $j$.  For a stationary
boundary these refinements enter only at the precomputation phase,
where the sparse matrix corresponding to the
local part is generated, so the subsequent cost of a time step does not depend on
$\Jref$.

On a moving boundary the local part is recomputed at every time step,
so that $\Jref$ enters the cost of every step.  Moreover, the term
$-\sqrt{\dast/\pi}\,(\curv-\veln)\mux/2$ of \eqref{eq:DA-onsurf}
enters the explicit time marching of \cref{sec:march} and contributes
the factor $-\sqrt{\dast/\pi}\,(\curv-\veln)$ to the density at the new
time step.  For stable marching, this factor should be small in
absolute value. We therefore take, at every step, the smallest
$\Jref\ge3$ with
\begin{equation}\label{eq:J-rule-moving}
\curv_{\max}\sqrt{\dast}\le1,
\end{equation}
so that $\bdyt$ is nearly straight on the scale $\sqrt{\dast}$ and the
curvature part of the factor is at most $1/\sqrt\pi$. The velocity part
$\sqrt{\dast/\pi}\,|\veln|$ is below $0.12$ in the example of
\cref{sec:feature-fish}. Since \eqref{eq:J-rule-moving} does not enforce \eqref{eq:J-rule}, the
convergence on a moving boundary in \cref{sec:feature-fish} is a
numerical observation.  The expansions of \cref{sec:asymp} use only the
branch of $\bdyt$ through the closest point, so both rules also require
every other branch to be farther than $2\sqrt{\dast\log(1/\eps)}$ from the target. This holds in all examples
of \cref{sec:results}.
\end{remark}

\begin{remark} \label{rmk:tables}
The kernels in \eqref{eq:diffkeru} are available in closed form for any $k$ 
in terms of exponential integrals, polynomials and Gaussians \cite{li09}.
They are smooth functions of $\tilde{r}^2$, and it is simpler and
faster to evaluate them from look-up tables (one for each time order
$k$) of piecewise Chebyshev expansions in $\tilde{r}^2$.
The kernels vanish for $\tilde r^2> 4 \log(1/\eps)$ to precision $\eps$,
and for $\tilde r^2>144$ to sixteen digits.
On a stationary boundary, we break $[0,144]$ into $1000$ subintervals of equal size,
with an expansion of degree $9$ on each. On a moving boundary, where the
kernels are evaluated at every time step, we reduce the degree to $2$ and
break $[0,4\log(1/\eps)]$ into $32$ subintervals per unit length.
\end{remark}

The treatment of the DLP is almost the same. The only change 
is that the difference kernels take the form
\begin{equation}\label{eq:diffkerdlp}
\diffker_k[D](\x,\y) = 
\frac{[\nor \cdot (\x-\y)]}{8 \pi} \int_{t - \dcut/4^{j-1}}^{t - \dcut/4^j}
e^{- \|\x-\y\|^2/4(t-\mytau)} (t-\mytau)^{k-2} \, d\mytau \, .
\end{equation}
In terms of the
universal 
difference kernels \eqref{eq:diffkeru}, we have
\begin{equation}\label{eq:diffker-D-universal} \diffker_k[D](\x,\y) = \frac12 [\nor \cdot (\x-\y)] 
 \delta_j^{k-1} \diffkeru_{k-1}(\tilde r) \, ,
\end{equation}
where $\tilde r^2 = \| \x-\y\|^2 /\delta_j$
and $\delta_j = \dcut/4^{j-1}$.
This yields the $K$th-order approximation
\begin{align}
\pcDL[\mux](\x, t) & \approx
\sum_{j=1}^{J}  \Biggl[
  \int_{\bdy} \diffker_0[D](\x,\y) \, \mux_0(\y) ds_\y +
  \int_{\bdy} \diffker_1[D](\x,\y) \, \mux_1(\y) ds_\y + \cdots  \nonumber \\
 &\quad + \frac{1}{(K-1)!} \int_{\bdy} \diffker_{K-1}[D](\x,\y) \, \mux_{K-1}(\y) ds_\y \Biggr], 
\label{eq:DL-stat-tele}
\end{align}
where
\begin{align}\label{eq:mu-taylork}
   \mux(\y, \mytau) &= \mux_0(\y) + (t-\mytau) \mux_1(\y) +
               \frac{1}{2} (t-\mytau)^2 \mux_2(\y) + \cdots \\
        &\quad + \tfrac{1}{(K-1)!} (t-\mytau)^{K-1}\,\mux_{K-1}(\y) +  O((t-\mytau)^K) .
\nonumber
\end{align}
It is straightforward to verify that
the remainder in \eqref{eq:DL-stat-tele} is $O(\dcut^{K+1/2})$ for
targets on $\bdy$, as for the single layer potential, but only $O(\dcut^K)$ for
targets near $\bdy$.  

\subsection{Dyadic refinement on moving boundaries}
\label{sec:moving-correction}

The method just described involves 
exchanging the order of integration in space and time, and
relies on the fact that the boundary is stationary. The moving case
is necessarily more complicated. For convenience, we repeat the definition
of the local SLP here:
\begin{equation}\label{eq:SL-def-moving}
\pcSL[\sig](\x, t) = \int_{t - \dcut}^{t - \dast}
 \int_{\bdyt[\mytau]} \Gheat(\x - \y, t - \mytau)\, \sig\, ds_\y\, d\mytau.
\end{equation}

Expanding on the moving-boundary treatment of \cite{li09,jiang2019arxiv}, 
and restricting ourselves to fourth-order accuracy in time, we 
write
\begin{equation}\label{eq:movingb-exp}
\begin{aligned}
   \y(\theta, \mytau) &\approx \y(\theta, t) +
\dot{\y}(\theta, t) (\mytau-t) +
\ddot{\y}(\theta, t) (\mytau-t)^2/2 \\
&\quad + \dddot{\y}(\theta, t) (\mytau-t)^3/6 +
\ddddot{\y}(\theta, t) (\mytau-t)^4/24,
\end{aligned}
\end{equation}
where the dots denote time derivatives at time $t$.
We may express the SLP in the form
\begin{equation}\label{eq:moving-b}
\pcSL[\sig](\x, t) = \int_{t - \dcut}^{t - \dast}
 \int_{\bdyt[t]} 
\frac{\exp\!\Bigl[-\frac{\|\x - \y(\theta, t)\|^2}{4(t - \mytau)}\Bigr]}
{4 \pi (t-\mytau)} 
h(\theta,\mytau; \x,t)
\, \tilde{\sig}(\theta,\mytau)
 ds_{\y(t)}\, d\mytau ,
\end{equation}
where
\begin{equation}\label{eq:hj-def}
h(\theta, \mytau; \x, t) =
\exp\Biggl[
-\frac{2\bigl(\x - \y(\theta, t)\bigr) \cdot \bigl(\y(\theta, t) - \y(\theta, \mytau)\bigr)
       }{4(t - \mytau)}
\Biggr] 
\end{equation}
and 
\begin{equation}\label{eq:sigtilde-def}
\tilde{\sigma}(\theta, \mytau) =
\exp\!\Bigl[ -\frac{\|\y(\theta, t) - \y(\theta, \mytau)\|^2} 
{4 (t-\mytau)} \Bigr]
\cdot \frac{|\partial_\theta \y(\theta, \mytau)|}{|\partial_\theta \y(\theta, t)|}
\cdot \sigma(\y(\theta,\mytau),\mytau). 
\end{equation}
There are several things to note about \eqref{eq:moving-b},
\eqref{eq:hj-def},
\eqref{eq:sigtilde-def}. First, the spatial integral is now taking place
over a {\em fixed} boundary, namely the boundary at the current time $t$. 
Second, the functions $h(\theta,\mytau;\x,t)$ and $\tilde{\sigma}(\theta,\mytau)$ 
are both smooth. Thus, we are now able to
exchange the order of integration in space and time,
as for the stationary case. For efficiency, however, we would like to 
remove the dependence of the exponent in \eqref{eq:hj-def} on $\mytau$. We use the approximation
\begin{equation}\label{eq:hj-approx}
\begin{aligned}
h(\theta, \mytau; \x, t) &\approx e^{\alpha_1}
\Bigl[ (\alpha_2^3/6 + \alpha_3 \, \alpha_2 + \alpha_4) (t-\mytau)^3 \\
&\quad + (\alpha_2^2/2 + \alpha_3) (t-\mytau)^2 + \alpha_2 (t-\mytau) +1 \Bigr],
\end{aligned}
\end{equation}
where
\begin{equation} \label{alphadef}
\begin{aligned}
\alpha_1 &= -\tfrac12\bigl(\x - \y(\theta, t) \bigr) \cdot 
\dot{\y}(\theta, t),\  \\
\alpha_2 &= \tfrac14\bigl(\x - \y(\theta, t) \bigr) \cdot 
\ddot{\y}(\theta, t),\  \\
\alpha_3 &= -\tfrac1{12}\bigl(\x - \y(\theta, t) \bigr) \cdot 
\dddot{\y}(\theta, t),\  \\
\alpha_4 &= \tfrac1{48}\bigl(\x - \y(\theta, t) \bigr) \cdot 
\ddddot{\y}(\theta, t). 
\end{aligned}
\end{equation}
This expression is 
obtained by substituting \eqref{eq:movingb-exp} into \eqref{eq:hj-def}
and expanding the exponential in powers of $t-\mytau$ up to order $(t-\mytau)^3$.
We also expand the modified density
$\tilde{\sigma}$ as 
\begin{equation}\label{eq:sigt-taylork}
\begin{aligned}
   \tilde{\sig}(\theta, \mytau) &= \tilde{\sig}_0(\theta) 
               + (t-\mytau) \tilde{\sig}_1(\theta) +
               \frac{1}{2} (t-\mytau)^2 \tilde{\sig}_2(\theta) + \cdots \\
     &\quad + \tfrac{1}{(K-1)!} (t-\mytau)^{K-1}\, \tilde{\sig}_{K-1}(\theta) +  O((t-\mytau)^K).
\end{aligned}
\end{equation}
The computation of the $\{ \tilde{\sig}_k \}$ is
easily accomplished by direct evaluation of 
\eqref{eq:sigtilde-def} at times $\{t,t-\dcut,t-2\dcut,t-3\dcut \}$
and Taylor expansion in time for each $\theta$.

Combining \eqref{eq:sigt-taylork}, \eqref{eq:hj-approx},
\eqref{eq:moving-b} and \eqref{eq:SL-stat-tele}, followed by 
a little algebra, we obtain the following theorem.

\begin{theorem} \label{thm:SLPloc}
Suppose that $\y(\theta,\mytau)$ is five times continuously differentiable for
$\mytau\in[t-\dcut,t]$ and that $\tilde{\sig}$ satisfies \eqref{eq:sigt-taylork} with $K=4$.
Then the local part of the single layer potential on a moving boundary
has the fourth-order accurate expansion
\begin{align}
\pcSL[\sig](\x, t) &=
\sum_{j=1}^{J} 
  \int_{\bdyt} e^{\alpha_1} \Bigl[ \diffker_0(\x-\y(\theta)) \, F_0(\theta) +
  \diffker_1(\x-\y(\theta)) \, F_1(\theta) \nonumber \\
\label{eq:SL-mov-tele}
  &\quad {}+ \diffker_2(\x-\y(\theta)) \, F_2(\theta) +
  \diffker_3(\x-\y(\theta)) \, F_3(\theta)
   \Bigr] \, |\partial_\theta \y(\theta, t)| d\theta \\
  &\quad {}+ O(\dcut^{4+1/2}) ,  \nonumber
\end{align}
where
\begin{equation} \label{eq:Fdef} 
\begin{aligned}
 F_0 &= \tilde{\sig}_0, F_1 = (\tilde{\sig}_1 + \alpha_2 \tilde{\sig}_0),
 F_2 = \tilde{\sig}_2/2 + \alpha_2 \tilde{\sig}_1 + \tilde{\sig}_0 (\alpha_2^2/2+\alpha_3),
\\
 F_3 &= \tilde{\sig}_3/6 + \tilde{\sig}_2 \, \alpha_2/2
 + \tilde{\sig}_1 (\alpha_2^2/2+\alpha_3)
 + \tilde{\sig}_0 (\alpha_2^3/6+\alpha_3 \alpha_2+\alpha_4). 
\end{aligned}
\end{equation}
\end{theorem}

\begin{remark}
Note that the factors $\alpha_i$ in
\eqref{alphadef} and, hence, the factors
$F_k$ in
\eqref{eq:Fdef} are target-specific. They need to be computed for each relevant
quadrature node during the dyadic refinement process, but each involves only
a few floating point operations. Since the (time-order) difference kernels 
have to be evaluated as well, the overhead is much less than evaluating 
$h(\theta, \mytau; \x, t)$ naively from \eqref{eq:hj-def}.
\end{remark}

\subsection{The DLP on moving boundaries}

In the same way, we may express the double layer potential in the form
\begin{align}\label{eq:dlp-moving-b}
\pcDL[\mux](\x, t) &= \int_{t - \dcut}^{t - \dast}
 \int_{\bdyt[t]} 
  \frac{\nor[\y(\theta,\mytau)] \cdot (\x - \y(\theta, \mytau))}{2(t - \mytau)}\,
\frac{\exp\!\Bigl[-\frac{\|\x - \y(\theta, t)\|^2}{4(t - \mytau)}\Bigr]}
{4 \pi (t-\mytau)}  \\
&\quad \times h(\theta,\mytau; \x,t)
\, \tilde{\mux}(\theta,\mytau)
 ds_{\y(t)}\, d\mytau , \nonumber
\end{align}
where
\begin{equation}\label{eq:mutilde-def}
\tilde{\mux}(\theta, \mytau) =
\exp\!\Bigl[ -\frac{\|\y(\theta, t) - \y(\theta, \mytau)\|^2} 
{4 (t-\mytau)} \Bigr]
\cdot \frac{|\partial_\theta \y(\theta, \mytau)|}{|\partial_\theta \y(\theta, t)|}
\cdot \mux(\y(\theta,\mytau),\mytau). 
\end{equation}

Let $\nor[\y(\theta,t)]$ denote the normal to $\bdyt$ at  
$\y(\theta,t)$ and let 
\begin{equation}\label{eq:normal-taylor}
   \nor[\y(\theta, \mytau)] \approx \nor[\y(\theta, t)] +  
{\nord[\y(\theta, t)]} (\mytau-t) +
{\nordd[\y(\theta, t)]} (\mytau-t)^2/2 +
{\norddd[\y(\theta, t)]} (\mytau-t)^3/6,
\end{equation}
let
\begin{equation} \label{betadef}
\begin{aligned}
\beta_0 &= \bigl(\x - \y(\theta, t) \bigr) \cdot 
\nor[\y(\theta, t)],\  \\
\beta_1 &= -\bigl(\x - \y(\theta, t) \bigr) \cdot 
\nord[\y(\theta, t)],\  \\
\beta_2 &= \tfrac12\bigl(\x - \y(\theta, t) \bigr) \cdot 
\nordd[\y(\theta, t)],\  \\
\beta_3 &= -\tfrac16\bigl(\x - \y(\theta, t) \bigr) \cdot 
\norddd[\y(\theta, t)],\ 
\end{aligned}
\end{equation}
and let 
\begin{equation}
\label{gammadef}
\begin{aligned}
\gamma_0 &= 0, \\
\gamma_1 &= -\dot{\y}(\theta, t) \cdot \nor[\y(\theta, t)],\  \\
\gamma_2 &= \tfrac12\ddot{\y}(\theta, t) \cdot \nor[\y(\theta, t)] +
\dot{\y}(\theta, t) \cdot \nord[\y(\theta, t)],\ \\
\gamma_3 &= -\tfrac16\dddot{\y}(\theta, t) \cdot \nor[\y(\theta, t)] -
\tfrac12\ddot{\y}(\theta, t) \cdot \nord[\y(\theta, t)] -
\tfrac12\dot{\y}(\theta, t) \cdot \nordd[\y(\theta, t)]. 
\end{aligned}
\end{equation}
Then 
\begin{equation}\label{eq:ndotx-taylor}
\nor[\y(\theta, \mytau)] \cdot 
\bigl(\x - \y(\theta, \mytau) \bigr) 
 = \sum_{k=0}^{3} (\beta_k-\gamma_k)(t-\mytau)^k + O((t-\mytau)^4).
\end{equation}

\begin{theorem}
Suppose that $\y(\theta,\mytau)$ is five times continuously differentiable for
$\mytau\in[t-\dcut,t]$, and let $\tilde{\mux}(\theta,\mytau)$ be given by
\eqref{eq:mutilde-def}
with the approximation
\begin{equation}\label{eq:mut-taylork}
\begin{aligned}
   \tilde{\mux}(\theta, \mytau) &= \tilde{\mux}_0(\theta) 
     + (t-\mytau) \tilde{\mux}_1(\theta) +
       \frac{1}{2} (t-\mytau)^2 \tilde{\mux}_2(\theta) \\
     &\quad + \tfrac{1}{6} (t-\mytau)^3\, \tilde{\mux}_{3}(\theta) +  O((t-\mytau)^4).
\end{aligned}
\end{equation}
Then
\begin{align}
\pcDL[\mux](\x, t) &= \sum_{j=1}^{J} \int_{\bdyt} e^{\alpha_1}
  \sum_{k=0}^{3} \tfrac12\,\delta_j^{k-1}\,
  \diffkeru_{k-1}(\tilde r)\, F^D_k(\theta)\, |\partial_\theta \y(\theta, t)| \, d\theta
  \label{eq:DL-moving-formula} \\
&\quad {}+ O(\dcut^{3+1/2}), \nonumber
\end{align}
where
\begin{equation} \label{FDdef}
\begin{aligned}
 F^D_0 &= (\beta_0 - \gamma_0) \, F_0, \\
 F^D_1 &= (\beta_0 - \gamma_0) \, F_1 + (\beta_1-\gamma_1) \, F_0, \\
 F^D_2 &= (\beta_0 - \gamma_0) \, F_2 + (\beta_1-\gamma_1) \, F_1 
 + (\beta_2-\gamma_2) \, F_0, \\
 F^D_3 &= (\beta_0 - \gamma_0) \, F_3 + (\beta_1-\gamma_1) \, F_2 
 + (\beta_2-\gamma_2) \, F_1 
 + (\beta_3-\gamma_3) \, F_0, 
\end{aligned}
\end{equation}
$\{\beta_k \}$ are given by \eqref{betadef},
$\{\gamma_k \}$ are given by \eqref{gammadef},
and $\{F_k \}$ are given by \eqref{eq:Fdef} with $\tilde{\mux}_k$ used in place of
$\tilde{\sig}_k$, $\delta_j=\dcut/4^{j-1}$ and $\tilde r=\|\x-\y(\theta)\|/\sqrt{\delta_j}$.
\end{theorem}

\begin{proof}
The result follows directly from 
\eqref{eq:hj-approx}, \eqref{eq:diffkerdlp}
and the analysis above. 
\end{proof}

\begin{remark}
\label{rmk:dlp-moving-order}
Note that we have lost one order of accuracy relative to the single
layer potential on moving geometries. Relative to the double layer
potential on stationary geometries, we have lost one order on $\bdyt$
and half an order near $\bdyt$.
The easiest way to see that this is to be expected is from examination of the 
asymptotic formulas \eqref{eq:DA-onsurf}, \eqref{eq:DA-offsurf}.
The velocity of the boundary is present in the terms of order $\sqrt{\dast}$, so that
the error is of the order $O(\dast^{1/2})$ using only the stationary geometry
approximation. Each time derivative of the boundary yields one 
order of improvement, so that accounting for the first 
three time derivatives (as we have done) leads to the indicated error.
For this reason, a marching scheme of order $K$ (\cref{sec:march})
evaluates the local part of the double layer potential on a moving
boundary with $K+1$ terms of \eqref{eq:DL-moving-formula}, the density
being interpolated in time to order $K+1$, and the local part of the
single layer potential with $K$ terms.
\end{remark}
 
\subsection{Algorithm for the evaluation of the local part}
\label{sec:loc-algorithm}

One reason for distinguishing the computation of the 
local part in stationary vs. moving geometries is that, in the stationary
case, we can precompute and store sparse matrices that contain the net
quadrature weights for the density
and its time derivatives at all nearby targets. 
Sparse matrix-vector products then account for the local part 
at every time step, as long as $\dcut = \dt$ remains fixed.
In the moving geometry case, that is not possible and we simply use the 
evaluation formulas on the fly.

Let us assume that the boundary $\bdy(\mytau)$ is divided into
$M$ curved segments $\Gamma_m(\mytau)$, $m = 1,\dots, M$,
with the $m$th segment given by $\y_m(\phi,\mytau)$, $\phi \in [-1,1]$
(see \cref{fig:geom}(b)).
We denote the standard Gauss--Legendre nodes and weights on $[-1,1]$
by $\{ \phi_n, w_n | n = 1,\dots,n_{\rm q} \}$ 
and the corresponding discretization nodes on the $m$th segment by 
$\{ \y_m(\phi_n,\mytau) \, | \, n = 1,\dots,n_{\rm q} \}$.

To obtain a high-order marching scheme in time,
we assume that, at time $t$,
the curve segment $\y_m(\phi,\mytau)$ is well-defined
on the domain $[-1,1] \times [t-K\dt,t]$
and that the densities $\sigma$, $\mux$ are available at
$\y_m(\phi_n,\mytau)$ for $n = 1,\dots,n_{\rm q}$ and $\mytau = t, t-\dt,\dots,t-K\dt$,
where $K$ is the desired temporal order of accuracy.
Initialization of such a process is discussed at the end of
\cref{sec:march}.

\begin{definition} $ $ 
We will refer to the boundary segments as \emph{chunks}.
Given a specified precision, we define
\begin{equation}\label{eq:bandwidth-eps}
   c(\eps) \;=\; 2\sqrt{\log(1/\eps)}.
\end{equation}
With $\delta_j=\dcut/4^{j-1}$ as in the proof of \cref{lem:diffker-scaling},
the product $c(\eps)\sqrt{\delta_j}$ is the distance beyond which
the difference kernel has decayed to the desired precision. 
For double precision accuracy, $c(\eps) \approx 12$. \\
The \emph{target list} for a chunk,
$T(\Gamma_m(t))$, is the set of boundary nodes and volume grid
points that are within a distance
$c(\eps)\sqrt{\dcut}$ of the chunk $\Gamma_m(t)$.
(The volume grid which is used to discretize the history part
is discussed in \cref{sec:boot,sec:hist}. The same grid is used
to evaluate the full temperature field in the domain as desired.)
\end{definition}

In the stationary case (\cref{alg:SL-fixed}), since each chunk is treated independently,
we drop the chunk index and time-dependence
and refer to $\y(\phi)$ rather than $\y_m(\phi,\mytau)$.
For the moment, we assume that
$\dcut = \dt = \dx^2$, where $\dx$ is the average spacing between discretization
points on $\Gamma_m$, and that
the number of refinement levels is $\Jref$. On input 
we assume we are given an integer array
${\cal I}_t$, where ${\cal I}_t(i)$ is the index in the
user-specified ordering of the $i$th point in the target list.
Finally, we assume we are given 
interpolation matrices $A_j \in \mathbb{R}^{2^j n_{\rm q} \times n_{\rm q}}$ 
that map functions given at
$n_{\rm q}$ nodes on the chunk to an {\em oversampled} set of
$2^j n_{\rm q}$ nodes for $j=1,\dots,J$.
Note that the range of the difference kernels at refinement level $j$ is 
$c(\eps)\sqrt{\delta_j} = c(\eps) \dx/2^{j-1}$ when $\dcut=\dx^2$.

\begin{algorithm}[!htbp]
\caption{Precomputation of the local SLP and DLP for a single chunk $\Gamma_m$}
\label{alg:SL-fixed}
\begin{algorithmic}[1]
\State \textbf{Initialization:} 
       Create two storage arrays for each time order $k = 0,\dots,K-1$ denoted by
       $\mathbf{S}_k,\mathbf{D}_k \in \bbR^{|T(\Gamma_m)| \times n_{\rm q}}$, where
       $|T(\Gamma_m)|$ is the size of the target list.
       $\mathbf{S}_k,\mathbf{D}_k$ will hold the relevant matrix entries of the 
       discretized SLP and DLP for the $k$th time order, respectively.
\State {For} $i = 1, \dots, |T(\Gamma_m)|$
\begin{align*}
\mathbf{S}_k(i,n) &= \frac{1}{k!}\sum_{j=1}^\Jref \sum_{n' = 1}^{2^j n_{\rm q}} 
 \delta_j^k \diffkeru_k(\tilde{r}_j) w_{n'} A_j(n',n) |\partial_\phi\y(\phi_{n'})|, \\
 \mathbf{D}_k(i,n) &= \frac{1}{k!}\sum_{j=1}^\Jref \sum_{n' = 1}^{2^j n_{\rm q}} 
 \frac12 [\nor \cdot \rr] \delta_j^{k-1} \diffkeru_{k-1}(\tilde{r}_j) w_{n'} A_j(n',n) |\partial_\phi\y(\phi_{n'})|,
\end{align*}
        where $\rr = \x({\cal I}_t(i))- \y(\phi_{n'})$, 
        $\tilde{r}_j = \| \rr \|/\sqrt{\delta_j}$, and $\delta_j = \delta/4^{j-1}$.
        $\y(\phi_{n'})$ and $\nor(\phi_{n'})$ are obtained by 
        interpolation from the original $n_{\rm q}$ nodes on the chunk, and the
        $\{ \phi_{n'} \}$ and $\{ w_{n'} \}$ are the nodes and weights of the $2^j n_{\rm q}$-point Gauss--Legendre rule.
\end{algorithmic}
\end{algorithm}

\begin{remark}
Once $\mathbf{S}_k$ and $\mathbf{D}_k$ are obtained for each chunk, they can be added
to a global sparse matrix. We use the standard coordinate format.
The length of the three relevant vectors (the row index vector, the column index vector,
and the vector of matrix values) is clearly
$\sum_{m=1}^M n_{\rm q} \cdot  |T(\Gamma_m)|$.
At each time step, the local parts at the targets are given by the
sparse matrix-vector products
\begin{equation}\label{eq:local-matvec}
\pcSL[\sig]+\pcDL[\mux]=\sum_{k=0}^{K-1}\bigl(\mathbf{S}_k\,\sig_k+\mathbf{D}_k\,\mux_k\bigr),
\end{equation}
where $\mathbf{S}_k$ and $\mathbf{D}_k$ now denote the global matrices, and
$\sig_k$ and $\mux_k$ are the coefficients of \eqref{eq:sig-taylork} and
\eqref{eq:mu-taylork} at the boundary nodes, computed from the
extrapolant or interpolant of the density used by the marching scheme
of \cref{sec:march}.
\end{remark}

For moving geometries, storing the sparse matrix for the local parts
$\pcSL[\sig]$, $\pcDL[\mux]$ is less helpful, as the 
entries change at every time step (although it could be worth the extra
effort when an outer iteration is required, such as when imposing
nonlinear boundary conditions). The algorithm is summarized in
\cref{alg:SL-moving}. The important new feature is the computation of the
Taylor expansion in time for all geometric
quantities in order to reduce the integral to one over a fixed boundary 
$\bdyt$.

\begin{algorithm}[!htbp]
\caption{Evaluation of the local SLP and DLP for a single, moving chunk $\Gamma_m$}
\label{alg:SL-moving}
\begin{algorithmic}[1]
\State \textbf{Initialization:}
       For each quadrature node $\phi_n$, $n = 1,\dots,n_{\rm q}$,
       compute the Taylor series
       in time for the functions $\tilde{\sig}(\phi, \mytau)$, 
       $\tilde{\mux}(\phi, \mytau)$ from \eqref{eq:sigtilde-def}, 
       \eqref{eq:mutilde-def} 
       in powers of $(t-\mytau)$ up to orders $K-1$ and $K$, respectively.
       (These are the functions
       $\tilde{\sig}_0(\phi),\dots,\tilde{\sig}_{K-1}(\phi)$ 
       and $\tilde{\mux}_0(\phi),\dots,\tilde{\mux}_{K}(\phi)$ 
       in \eqref{eq:sigt-taylork}, \eqref{eq:mut-taylork}.) \\
       For each quadrature node $\phi_n$, $n = 1,\dots,n_{\rm q}$,
       compute the Taylor series
       in time for the boundary according to \eqref{eq:movingb-exp}.
\State {For} $i = 1, \dots, |T(\Gamma_m)|$,
\[ \pcSL[\sig](\x({\cal I}_t(i))) = \sum_{k=0}^{K-1} \sum_{j=1}^\Jref \sum_{n' = 1}^{2^j n_{\rm q}} 
 \delta_j^k e^{\alpha_1}\diffkeru_k(\tilde{r}_j) F_k w_{n'} |\partial_\phi\y(\phi_{n'})|,
\]
\[ \pcDL[\mux](\x({\cal I}_t(i))) = \sum_{k=0}^{K} \sum_{j=1}^\Jref \sum_{n' = 1}^{2^j n_{\rm q}} 
\tfrac12\delta_j^{k-1} e^{\alpha_1}\diffkeru_{k-1}(\tilde{r}_j) F^D_k w_{n'} |\partial_\phi\y(\phi_{n'})|,
\]
where $F_k$ is computed from \eqref{eq:Fdef}, and
$F^D_k$ is computed from \eqref{FDdef}, \eqref{betadef} and \eqref{gammadef},
with $\tilde{\mux}_k$ in place of $\tilde{\sig}_k$ in the $F_k$ of \eqref{FDdef}.
Since these formulas are given only for $k\le3$, the algorithm applies
to $K\le3$.
In both cases, $\rr = \x({\cal I}_t(i))- \y(\phi_{n'})$,
        $\tilde{r}_j = \| \rr \|/\sqrt{\delta_j}$, and $\delta_j = \delta/4^{j-1}$.
        The values of $\y$, $\nor$ and their time derivatives, of
        $\tilde{\sig}_k$ and $\tilde{\mu}_k$, and of $|\partial_\phi\y|$ at
        $\phi_{n'}$ are interpolated from the original $n_{\rm q}$ nodes on
        the chunk.  $\phi_{n'}$ and $w_{n'}$ are the nodes and weights of the $2^j n_{\rm q}$-point Gauss--Legendre rule.
        The local parts at a target are the sums of these values over all
        chunks whose target lists contain it.
\end{algorithmic}
\end{algorithm}

\begin{remark}
Carried out naively, Algorithms \ref{alg:SL-fixed} and \ref{alg:SL-moving} are not as
efficient as possible.
They seem to involve computing contributions to the layer potentials at each target
point from all oversampled points at every level of refinement.
By making use of \cref{lem:diffker-scaling} and
\eqref{eq:bandwidth-eps}, however, we can ignore such interactions
if the source-target distance is greater than $c(\eps) \sqrt{\delta_j}$.
This is easily accomplished by superimposing on the region of influence of 
$\Gamma_m$ a uniform grid with spacing
$c(\eps) \sqrt{\delta_j}$. Bin-sorting the oversampled sources and targets
on that data structure at each refinement level allows, for any target, 
considering only the sources
within the nearest neighbors of the sorting grid. 
With this additional sorting step,
the number of kernel evaluations per refinement level is held constant.
On a moving boundary, the kernel is centered near the earlier position of
the source, so the neglected interactions are bounded by
$e^{-\max(c(\eps)-\sqrt{\delta_j}\,|\dot{\y}|,\,0)^2/4}$ rather than by $\eps$, where $|\dot{\y}|$ is the largest source speed on $[t-\delta_j,t]$.
\end{remark}

\begin{remark}
\label{rmk:saterr}
One subtle feature of the preceding scheme is that, in the process of
dyadic refinement, we use a fixed-order quadrature rule, beginning
with $n_{\rm q}$ nodes on the original chunks.
For every level, we oversample the curve and density
by a factor of 2 and make the integrand
twice as narrow. The number of nodes per width of the kernel,
proportional to $n_{\rm q}\sqrt{\dcut}/|\Gamma_m|$ on a chunk $\Gamma_m$,
is therefore the same at every level, and the quadrature error does not
decrease as $J$ grows.
We refer to this as the {\em saturation error} for the specific choice of $n_{\rm q}$.
For a straight chunk of length $\sqrt{8\dcut}$ (the longest in
\cref{sec:hilbert} and the average in \cref{sec:feature-fish}) and unit
density, a direct computation gives saturation errors of about
$2\times10^{-9}\sqrt{\dcut}$ for the single layer potential and
$10^{-9}$ for the double layer potential when $n_{\rm q}=4$, and errors
at the level of rounding when $n_{\rm q}=8$.
If higher precision is required, the saturation
error is easily controlled by first oversampling to a sufficiently
large $n_{\rm q}$ before beginning the dyadic refinement process.

When the chunks differ significantly in length, the oversampling on each
must be commensurate with its length.

A second limit comes from the density itself.  Near $\bdyt$ the double
layer potential contains the jump term $\pm\frac12\mux$ of
\eqref{eq:jump-d}, so the error of the polynomial interpolant of $\mux$
on each chunk, of the order $O(\dx^{n_{\rm q}})$, enters the potential near
$\bdyt$ without the smoothing of the integral operator.  Under the
scaling \eqref{eq:parabolic-cfl} this error is $O(\dcut^{n_{\rm q}/2})$, so a
fourth-order scheme requires $n_{\rm q}\ge8$, while $n_{\rm q}=4$ suffices for a
second-order one.
\end{remark}
\section{The bootstrap part}
\label{sec:boot}

The algorithms for evaluating 
the bootstrap parts $\pcSB[\sig], \pcDB[\mux]$ are essentially the same
as \cref{alg:SL-fixed} and \cref{alg:SL-moving}.
The only differences are (1) that the 
relevant time interval is 
$[t - 2\dcut, t - \dcut]$, 
(2) that the time interval is not subdivided, since the bootstrap kernel 
is well resolved on the given boundary discretization when
the curve and the density are oversampled {\em once} to $2n_{\rm q}$ nodes
on each chunk, 
and (3) that the difference kernel to be used is 
\begin{equation}\label{eq:diffkerub}
\diffkeru^B_k(\tilde{r}) = \frac{1}{4\pi} \int_{1}^{2}
e^{- \tilde{r}^2 / 4s}\, s^{k-1}\, ds \, ,
\end{equation}
rather than \eqref{eq:diffkeru}.

Note that the difference kernel for the bootstrap part is broader than for the local
part, since diffusion has taken place for a time of up to $2\dcut$.
The distance for exponential decay to precision $\eps$ is now
$c(\eps) \sqrt{ 2 \dcut}$, rather than  
$c(\eps) \sqrt{ \dcut}$. Thus, the target list is about $\sqrt{2}$ times larger
for boundary points and about twice as large for volume grid points.
Recall also that the bootstrap part is $C^\infty$ at time $t$ since diffusion has taken
place for a time of {\em at least} $\dcut$.

It is at the bootstrap stage that the temperature field induced by the layer potential
densities is transferred to the adaptive spatial grid. 
The grid points that need to be incremented are those that are in the
target lists for the chunks on $\Gamma$, all lying in a neighborhood of the boundary.
Once the bootstrap part has been evaluated on the adaptive grid at time step $t_n=n\dt$, 
it is merged with the history part and is an intrinsic part of the history for time step
$t_{n+1}$ and beyond.

\subsection{Optimal grids for resolving the bootstrap and history parts on a stationary domain}
\label{sec:optgrid}
The results in \cite{wang2017thesis,jiang2019arxiv} permit us to establish
fairly precise estimates
for the number of degrees of freedom needed to resolve the bootstrap and history parts
of layer potentials. Perhaps surprisingly, for a fixed tolerance, the number of 
points needed in a stationary domain $\Omega$ is of the same order as the number of 
points on the boundary, under the assumption \eqref{eq:parabolic-cfl}.
To see this, we will make
use of the following lemma.

\begin{lemma}
\label{lem:optgrid}
Let $0<\eps\le1/2$, and let $B$ be a box of side length $r$. Suppose that
either (a) $r\le\sqrt{\dcut}$, or (b) $B$ is separated from $\bdy$ by a
distance of at least $r$. Then, for $t\le T$,
the {\em bootstrap and history parts} of $\SLP{\sig}$ and $\DLP{\mux}$ are
represented in $B$ by a truncated Taylor series with $O(\log^2(1/\eps))$
terms, to an absolute precision
$\eps\max_{\bdy\times[0,t]}(|\sig|+|\mux|)$. The constant in
$O(\log^2(1/\eps))$ depends only on $\bdy$ and $T$.
\end{lemma}

\begin{proof}
The proof follows from standard estimates of the smoothness of Hermite functions
and Cram\'er's inequality, as in the error analysis of the Taylor series in the
fast Gauss transform \cite{greengard1991fgt,strain1991vfgt}.
For a lag $s=t-\mytau\ge\dcut$ and a source point $\y\in\bdy$, the
coefficients of the Taylor series of $e^{-\|\x-\y\|^2/4s}$ about the center
of $B$ are Hermite functions of the displacement of $\y$ from the center,
scaled by $\sqrt{4s}$.
Cram\'er's inequality bounds the term of degree $n$ in each variable on $B$ by a
constant times $(r^2/8s)^{n/2}(n!)^{-1/2}$, multiplied by a Gaussian in the
distance from $\y$ to the center of $B$ with half the original exponent.
In case (a), $r^2/s\le1$ for every lag $s\ge\dcut$, and the remainder after $p$ terms in each variable decreases
faster than geometrically with $p$.
In case (b), every point of $\bdy$ is at a distance of at least $3r/2$ from
the center of $B$, and the Gaussian factor makes the remainder decrease
geometrically with $p$, uniformly in $s$.
The double layer kernel is the Gaussian multiplied by
$\nor[\y]\cdot(\x-\y)/(2s)$, and on a $C^2$ boundary
$|\nor[\y]\cdot(\x-\y)|$ is bounded by the distance from $\x$ to
$\bdy$ plus a constant times $\|\x-\y\|^2$. Since the length of $\bdy$
in a disk is also bounded by a constant times its radius, the integrals of these bounds against the densities over
$\bdy$ and over the lags in $[\dcut,t]$ are bounded independently of $\dcut$
and $r$. This gives the stated precision with $p=O(\log(1/\eps))$.
For case (b), see also Theorem~2.3 of \cite{wang2017thesis}.
\end{proof}

The following lemma bounds the size of an adaptive quadtree that
resolves a curve (for the construction of quadtrees, see, for example,
Chapter 14 of \cite{compgeombook}). In a quadtree on the unit box, the
unit box is at level $0$, and subdividing a box at level $l$ produces
four boxes of half its side at level $l+1$. A box at level $l$
therefore has side $2^{-l}$. A quadtree is {\em level-restricted} if any
two leaf nodes that share a boundary point are at most one level apart
\cite{sundar2008sisc}.

\begin{lemma}
\label{lem:adaptree}
Suppose that $\Gamma$ consists of $Q$ curves of total length $|\Gamma|$,
contained in the unit box, and let $L\ge1$ be an integer. Let
$\mathcal T$ be the coarsest level-restricted quadtree on the unit box
in which every box at a level $l<L$ that intersects $\Gamma$ is
subdivided. Then $L$ is the finest level of $\mathcal T$, and
$\mathcal T$ has at most $1+100\,(|\Gamma|\,2^L+QL)$ boxes.
\end{lemma}

\begin{proof}
We first show that every subdivided box $B$ of $\mathcal T$ is at a
level $l<L$ and satisfies
\begin{equation}\label{eq:dist-subdivided}
\mathrm{dist}(B,\Gamma)=\min_{\x\in B}\mathrm{dist}(\x,\Gamma)\le\sqrt2\,2^{-l}.
\end{equation}
For this, let $\mathcal T'$ be the quadtree on the unit box in which a
box $B$ at level $l$ is subdivided if $l<L$ and
$\mathrm{dist}(B,\Gamma)\le\sqrt2\,2^{-l}$. Every box at a level $l<L$
that intersects $\Gamma$ is subdivided in $\mathcal T'$. The tree
$\mathcal T'$ is also level-restricted. Indeed, suppose that a leaf node
$A$ of $\mathcal T'$ at level $m$ shares a boundary point $\x$ with a
leaf node $C$ at level $m+2$ or finer. The ancestor $P$ of $C$ at level
$m+1$ is subdivided and contains $\x$. Hence $m+1<L$ and
\begin{equation}\label{eq:dist-ancestor}
\mathrm{dist}(A,\Gamma)\le\mathrm{dist}(\x,\Gamma)
\le\mathrm{dist}(P,\Gamma)+\mathrm{diam}(P)
\le 2\sqrt2\,2^{-(m+1)}=\sqrt2\,2^{-m}.
\end{equation}
Thus $A$ is subdivided in $\mathcal T'$, contrary to the assumption
that $A$ is a leaf node. The boxes subdivided in both of two such trees
form a third such tree, so the coarsest such tree, $\mathcal T$, is
refined by every such tree. Hence every box subdivided in $\mathcal T$ is
also subdivided in $\mathcal T'$.
This proves the claim. In particular, no box at level $L$ is subdivided
in $\mathcal T$. Since the
boxes at level $L-1$ that intersect $\Gamma$ are subdivided, $L$ is the
finest level of $\mathcal T$.

For the count, fix a level $l<L$, let $h=2^{-l}$, and divide each curve into the smallest
number of arcs of length at most $h$. Since each curve needs at most one
arc more than its length divided by $h$, this gives at most $|\Gamma|/h+Q$
arcs. Each arc lies in the axis-parallel square of side $h$ centered at
its midpoint. The points within a distance
$\sqrt2\,h$ of that square lie in a square of side $(1+2\sqrt2)\,h<4h$,
which intersects at most $25$ boxes at level $l$. By the bound on
$\mathrm{dist}(B,\Gamma)$, every subdivided box at level $l$ contains a
point within a distance $\sqrt2\,h$ of $\Gamma$, and therefore
intersects one of the larger squares. Thus at most
$25\,(|\Gamma|\,2^l+Q)$ boxes at level $l$ are subdivided. Since every box of
$\mathcal T$ other than the unit box is one of the four children of a
subdivided box, the number of boxes in $\mathcal T$ is at most
\begin{equation}\label{eq:box-count}
1+4\sum_{l=0}^{L-1}25\,(|\Gamma|\,2^l+Q)\le 1+100\,(|\Gamma|\,2^L+QL).
\end{equation}
\end{proof}

We may now state the main result.

\begin{theorem}
\label{thm:optgrid}
Suppose that a boundary $\Gamma$, consisting of one or more closed curves, is
contained in the unit box,
discretized with $N_\Gamma$ points, equispaced in arclength with a
spacing $\dx$, and suppose that $\dcut$ satisfies \eqref{eq:parabolic-cfl} and that
$0<\eps\le1/2$. Then, an adaptive quadtree with $O(N_\Gamma)$ boxes is sufficient to
resolve the history and bootstrap parts of a layer heat potential defined
over $\Gamma$, with a grid of $O(N_\Gamma\log^2(1/\eps))$ points.
\end{theorem}

\begin{figure}
\centerline{\includegraphics[width=0.9\linewidth]{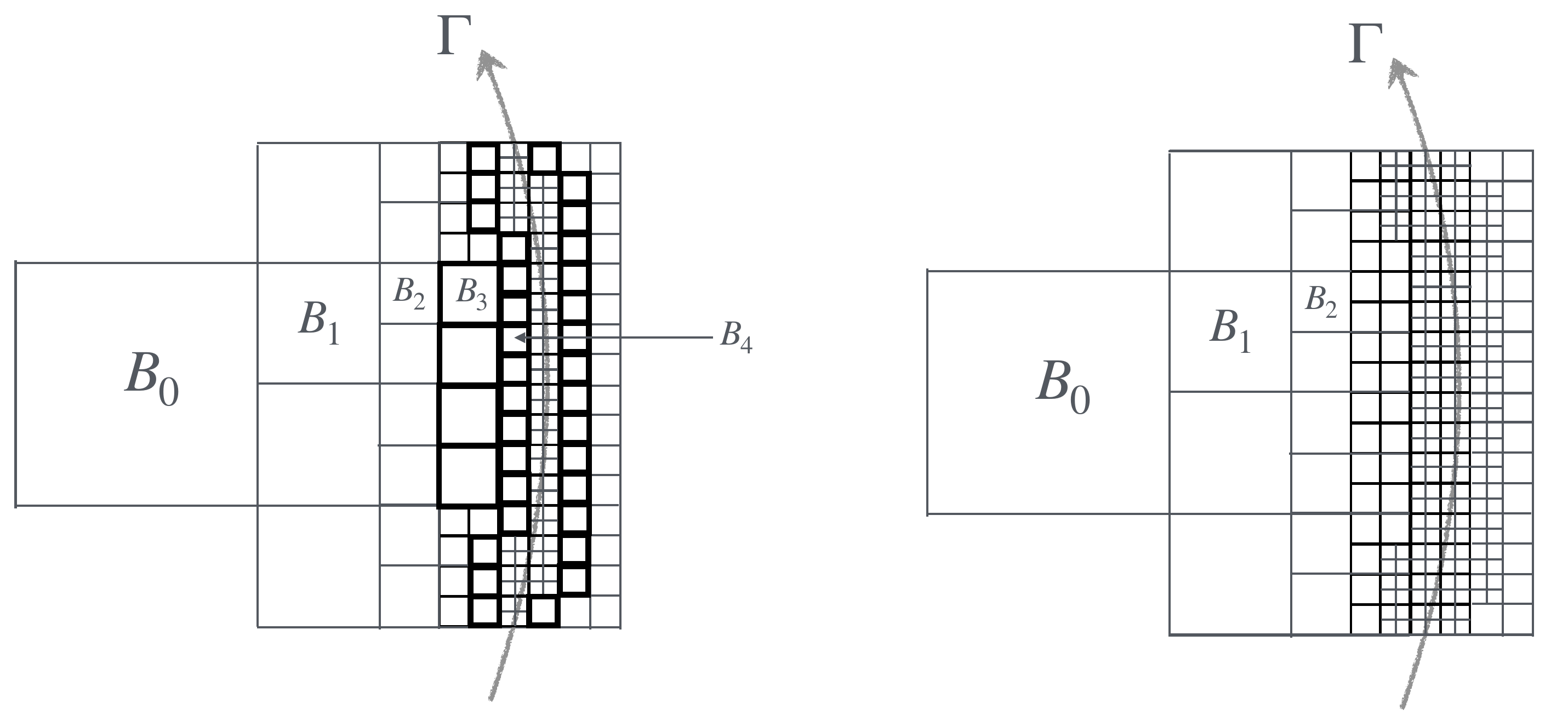}}
\caption{The resolving grid for the smooth part of a layer potential using an
adaptive quadtree. On the left is part of the tree of \cref{lem:adaptree} for a boundary
$\Gamma$ discretized uniformly in arclength with spacing $\dx$. It is
almost, but not quite, sufficiently refined to resolve the history and
bootstrap parts. The leaf nodes $B_0$, $B_1$ and $B_2$ are separated from
$\Gamma$ by a box of their own size. Leaf nodes such as $B_3$ may be separated from $\Gamma$
by only one box at the next finer level, and the smaller leaf nodes
marked with thick boundaries are not separated from $\Gamma$ by a box of
their own size. $B_4$ marks one such leaf node. On the right is the {\em resolving grid}, in which
the leaf nodes marked with thick boundaries have been subdivided once,
as in the proof of \cref{thm:optgrid}.
}
\label{fig:optgrid}
\end{figure}

\begin{proof}
Since $\Gamma$ is discretized uniformly in arclength, its total length
is $|\Gamma|=N_\Gamma\dx$. Let $\mathcal T$ be the quadtree of
\cref{lem:adaptree}, with $L$ chosen so that $\sqrt{\dcut}/2<2^{-L}\le\sqrt{\dcut}$, and
let $Q$ be the number of curves that make up $\Gamma$. Since
$|\Gamma|\,2^L<2|\Gamma|/\sqrt{\dcut}\le2N_\Gamma/\sqrt{c_0}$ by
\eqref{eq:parabolic-cfl} and $L=O(\log(1/\dx))$, $\mathcal T$ has
$O(N_\Gamma+QL)=O(N_\Gamma)$ boxes for a fixed boundary. Let us denote
the leaf nodes which intersect $\Gamma$ as {\em irregular} leaf nodes.
From \cref{lem:optgrid}, since a time $\dcut$ has elapsed, the
smooth part of a layer potential is resolved on every box at level $L$
with $O(p^2)$ grid points to precision $\eps$
with $p = O(\log(1/\eps))$. 
More critically, since $\mathcal T$ is level-restricted and every box at a
level below $L$ that intersects $\Gamma$ is subdivided, any leaf node at level
$l = 0,\dots,L-2$ is separated from the boundary by {\em at least} a box at
level $l+1$ (see, for example, $B_3$ in the left-hand plot of \cref{fig:optgrid}).
A leaf node at level
$l = L-1$, on the other hand, could be adjacent to an irregular leaf node.
In both cases, however, a single subdivision of the leaf node is sufficient to 
guarantee that the refined boxes are either 
separated from the boundary by a box of their own size, or at level $L$ themselves.
In either case, \cref{lem:optgrid} guarantees that
the smooth part of the layer potential is resolved
with $O(\log^2(1/\eps))$ grid points to precision $\eps$.
Carrying out these extra refinements where needed results in the {\em resolving grid},
illustrated in the right-hand plot of \cref{fig:optgrid}.
It has at most four times as many leaf nodes as $\mathcal T$, hence
$O(N_\Gamma)$ leaf nodes and $O(N_\Gamma\log^2(1/\eps))$ grid points.
Subdividing every leaf node of $\mathcal T$ once instead gives, by the same
argument, a resolving grid that is also level-restricted, as the FGT of
\cref{sec:hist} requires, with exactly four times as many leaf nodes as
$\mathcal T$.
\end{proof}

\subsection{Adaptive grids for the bootstrap and history parts on a moving domain}
\label{sec:optgrid_moving}

We turn now to a moving boundary.  The grid can no longer be built once: the bootstrap
part follows $\bdyt$, and the history part spreads and smooths as it
is propagated.  We therefore build a new level-restricted quadtree at
every time step.

\begin{algorithm}[!htbp]
\caption{Advancing the volume grid for one time step with a moving boundary}
\label{alg:map-bootstrap}
\begin{algorithmic}[1]
\State (Bootstrap tree.) Build a level-restricted tree
$\mathcal T_B$ for $\Gamma(t_{n+1})$.  Leaf nodes are refined until
the bootstrap double layer potential of unit density on
$\Gamma(t_{n+1})$ satisfies the resolution criterion
\eqref{eq:resolution-criterion}, and until every leaf node contains at
most $4n_{\rm q}$ boundary nodes or has side comparable to the boundary node
spacing.  The second condition keeps $\Gamma(t_{n+1})$ resolved where
the bootstrap part is small.  In addition, every leaf node within
distance $\frac12 c(\eps)\sqrt{2\dcut}$ of $\Gamma(t_{n+1})$ is refined
to side at most $6\sqrt{2\dcut}$, so that the strip in which the
bootstrap part is concentrated is resolved also between the points at
which the resolution criterion is checked.  The cost is linear in the number of
boundary nodes and leaf nodes.
\State (History.) Propagate $u_H^\ast(\cdot,t_n)$ by one time step
with the FGT of \cref{sec:hist}.  The FGT returns
$u_H(\cdot,t_{n+1})$ on its own adaptive output tree $\mathcal T_H$,
which it refines and coarsens as needed, and at the boundary nodes of
$\Gamma(t_{n+1})$.
\State (Merge.) Let $\mathcal T_{n+1}$ be the coarsest
level-restricted tree that refines both $\mathcal T_B$ and
$\mathcal T_H$, and interpolate $u_H(\cdot,t_{n+1})$ from the leaf
nodes of $\mathcal T_H$ to the Chebyshev nodes $\mathcal X_{n+1}$ of
$\mathcal T_{n+1}$.  The cost is linear in the number of leaf nodes.
\State (Bootstrap.) Evaluate $\pcSB[\sig](\x,t_{n+1})$ and
$\pcDB[\mux](\x,t_{n+1})$ at the nodes of $\mathcal X_{n+1}$ within
distance $c(\eps)\sqrt{2\dcut}$ of $\Gamma(t_{n+1})$, by
\cref{alg:SL-moving} with the difference kernel \eqref{eq:diffkerub},
and add them to $u_H$ to obtain $u_H^\ast(\cdot,t_{n+1})$.  The
bootstrap part is computed directly at every node, never interpolated.
\end{algorithmic}
\end{algorithm}

Suppose that at time $t_n$ the function
\begin{equation}\label{eq:source-history-bootstrap}
   u_{H}^\ast(\x,t_n) = u_{H}(\x,t_n)+\pcSB[\sig](\x,t_n) +\pcDB[\mux](\x,t_n),
\end{equation}
the history part $u_H=\pcSH[\sig]+\pcDH[\mux]$ incremented by the
bootstrap part, is known at the tensor-product Chebyshev nodes
${\mathcal X}_n$ of the leaf nodes of a quadtree $\mathcal T_n$.
\Cref{alg:map-bootstrap} produces the tree $\mathcal T_{n+1}$ and the
values of $u_H^\ast(\cdot,t_{n+1})$ on it.

Since $\mathcal T_{n+1}$ refines $\mathcal T_H$ and $\mathcal T_B$, it
resolves the history part and the bootstrap double layer potential of
unit density, which serves as a refinement indicator for the bootstrap
part.  Note that the (known) densities on
the time interval $[t_n - \dcut,t_n]$, which were responsible for the
local and asymptotic parts at time $t_n$, become the densities
responsible for the bootstrap part at time $t_{n+1}$.

\begin{remark}
Given the tree $\mathcal T_{n+1}$,
the target list for each chunk $T(\Gamma_m(t))$ is obtained 
by scanning only a region of size $c(\eps)\sqrt{\dcut}$
about each point on the chunk. Given our assumption \eqref{eq:parabolic-cfl},
the work for this step scales linearly.
See \cite{jiang2024sirev} for further details.
\end{remark}

\section{Evolution of the history part}
\label{sec:hist}

The history part $u_{H}(\x,t_{n+1})$ at time $t_{n+1}$ is obtained
by evolving $u_{H}^\ast(\x,t_n)$ under heat flow for one time step
$\dt = \dcut$:
\begin{equation}\label{eq:fh-recurrence}
   u_{H}(\x, t_{n+1})
   = \Iop[u_{H}^\ast(\cdot,t_n)](\x,\dcut),
\end{equation}
where $\Iop$ is the initial potential operator defined in \eqref{eq:initial-potential}.
As in \cite{jiang2019arxiv}, this follows from the definitions \eqref{eq:SH-def} and \eqref{eq:SB-def} of the
history and bootstrap parts,
\eqref{eq:source-history-bootstrap},
and the semigroup identity \eqref{eq:semigroup}.

The calculation of \eqref{eq:fh-recurrence}
is carried out using the adaptive FGT
of \cite{jiang2024sirev}. As noted above, we assume that 
$u_{H}^\ast(\x,t_n)$ is resolved on a level-restricted quadtree.
We refer to
\cite{jiang2024sirev} for a detailed description of the FGT,
and note only a few things here about the resolving
grid.

\begin{enumerate}
\item We represent the history part using a $k \times k$ Chebyshev 
(or Legendre) grid on every leaf node of the quadtree $\mathcal T_n$.
\item We assume that the domain $\domt$ remains within a fixed box
$D$ for all $t \in [0,T]$.
\item Our monitor for resolving a function $f(x_1,x_2)$ is based on
the ``tails" of its Chebyshev (or Legendre) series on each leaf node $B$,
\begin{equation}\label{eq:cheb-series} f(x_1,x_2) = \sum_{\alpha_1=0}^{k-1} \sum_{\alpha_2=0}^{k-1}
c_{\alpha_1,\alpha_2}  T_{\alpha_1}(x_1) T_{\alpha_2}(x_2).
\end{equation}
Let $e(B)$ be the root-mean-square of the coefficients $c_{\alpha_1,\alpha_2}$ with
\begin{equation}\label{eq:tail-set} (\alpha_1+1)^2+(\alpha_2+1)^2\ge k^2. \end{equation}
Resolution requires that 
\begin{equation}
\label{eq:resolution-criterion}
\frac{\sqrt{V}}{2}\, e(B) \leq \eps\, \frac{\|f\|_{L^2(D)}}{|D|^{1/2}},
\end{equation}
where $V$ denotes the leaf node area and $|D|$ the area of $D$.
Leaf nodes for which \eqref{eq:resolution-criterion} fails are refined.
\item The FGT of \cite{jiang2024sirev} produces an output grid that is refined wherever
the temperature field after evolution violates \eqref{eq:resolution-criterion}.
It also {\em coarsens} the mesh automatically, as follows:
for any four child leaf nodes, if the parent's Chebyshev grid
resolves the output temperature field to the tolerance $\eps$, the
child nodes are deleted.
\item As noted in the preceding section, for stationary boundaries, the 
tree that resolves the history part can be computed {\em a priori}.
No further refinement or coarsening is needed so long as the time step and 
tolerance are fixed. 
\end{enumerate}

\begin{remark}
For a stationary boundary, \cref{thm:optgrid} bounds the number of
volume grid points by $O(N_\Gamma\log^2(1/\eps))$, so the cost of evolving
the history part and adding the bootstrap part is proportional to
$N_\Gamma$.  We have not proved
the analogous bound for a moving boundary. In the example of
\cref{sec:feature-fish}, the number of volume grid points at the final time grows
by a factor of about $2.7$ when $N_\Gamma$ triples.
\end{remark}

\begin{remark}
For interior problems, it is convenient to
use the periodic Green's function for the
enclosing box $D$, rather than the free-space Green's function.
The evolution of the history part is carried out by the 
periodic FGT \cite{jiang2024sirev}. 
So long as the domain $\domt$  
is far enough from the boundary of $D$ that the influence of 
periodic images is negligible over a time interval of 
size $2\dcut$, the asymptotic, local, and bootstrap parts 
can be computed as described above with exponentially
small error. This requires only that the distance between $\domt$  
and the boundary of $D$ is of the order
$c(\eps)\sqrt{2\dcut}$, where $c(\eps)$ is given by
\eqref{eq:bandwidth-eps}, a negligibly sized buffer region.
For problems exterior to a set of closed curves, but embedded in a periodic box, as in \cref{sec:barnett},
the periodic Green's function is the Green's function of the problem
itself, and the same condition applies to the distance between $\bdyt$
and the boundary of $D$.
\end{remark}

\section{Time marching}
\label{sec:march}

Now that we have methods in place to evaluate all four parts of 
single and double layer potentials, we turn to the solution of the 
integral equation \eqref{eq:bie-dir} for the Dirichlet problem.
The Neumann and Robin problems lead to integral equations of the same
form, but they also require the normal derivative of the single layer
potential on $\bdyt$, whose asymptotic part we do not derive here.
Since the variety of marching schemes is vast (as it is for ordinary
differential equations), we limit our attention to linear multistep
methods of predictor-corrector type.
For this, let us assume that the time step $\dt = \dcut$ is fixed, that we seek a solution 
of order $\dt^K$, and that $n \geq K-1$. Initialization (common to all
high-order linear multistep methods) is deferred
to the end of this section.

We seek to determine the density
$\mux(\x, t_{n+1})$ on $\bdyt[t_{n+1}]$ that satisfies
\begin{equation}\label{eq:bie-discrete}
   \half\,\mux(\x, t_{n+1}) - \DLP{\mux}(\x, t_{n+1}) = -f(\x, t_{n+1}),
   \qquad \x \in \bdyt[t_{n+1}].
\end{equation}
From \cref{sec:fourpiece}, we have
\begin{equation}\label{eq:DLP-fourpiece}
   \DLP{\mux}(\x, t_{n+1})
      = \pcDH[\mux](\x, t_{n+1}) + \pcDB[\mux](\x, t_{n+1}) + \Dop_{\rm singular}[\mux](\x, t_{n+1}),
\end{equation}
where 
\begin{equation}\label{eq:DLP-loc}
   \Dop_{\rm singular}[\mux](\x, t_{n+1})
      =  \pcDL[\mux](\x, t_{n+1}) + \pcDA[\mux](\x, t_{n+1}).
\end{equation}
Note that the history and bootstrap parts $\pcDH[\mux]$ and
$\pcDB[\mux]$ involve only known densities, while
$\Dop_{\rm singular}[\mux]$ involves the unknown density on the time interval
$[t_n,t_{n+1}]$.
Thus, we can rewrite \eqref{eq:bie-discrete} in the form
\begin{equation}\label{eq:bie-local-equation}
\begin{aligned}
   \mux(\x, t_{n+1}) - 2 \Dop_{\rm singular}[\mux](\x, t_{n+1})
   &= -2f(\x, t_{n+1}) + 2\pcDH[\mux](\x, t_{n+1}) \\
   &\quad + 2\pcDB[\mux](\x, t_{n+1}) .
\end{aligned}
\end{equation}

\begin{definition} 
Given the densities $\mux(\x,t_n),\dots,\mux(\x,t_{n-K+1})$, let us denote by
$\bar\mux_K(\x,\mytau)$ the $K$th-order extrapolant in time of the known data
to the time interval $[t_n,t_{n+1}]$. 
\end{definition} 

We will refer to the first-order accurate marching scheme
\begin{equation}\label{eq:bie-euler}
\begin{aligned}
   \mux(\x, t_{n+1}) & := 2 \, \left(
 -f(\x, t_{n+1}) + \Dop_{\rm singular}[\bar\mux_1](\x, t_{n+1}) \right. \\
&\quad \left. {}+ \pcDH[\mux](\x, t_{n+1}) + \pcDB[\mux](\x, t_{n+1}) \right) 
\end{aligned}
\end{equation}
as the {\em forward Euler} method for \eqref{eq:bie-local-equation}.
All quantities on the right-hand side are known explicitly and 
computed by the methods described in the preceding sections.
A $K$th-order predictor-corrector scheme is equally straightforward. 
Assuming $N_{\rm corr}$ corrector steps, we have the following procedure:

\begin{algorithm}[!htbp]
\caption{$K$th-order predictor-corrector method for the Dirichlet problem}
\label{alg:PC-K}
\begin{algorithmic}[1]
\State 
Let $\mux^\ast_0(\x,\mytau)  = \bar\mux_K(\x,\mytau)$, the
$K$th-order extrapolant of the density from previous time steps
for the time interval $[t_n,t_{n+1}]$.
\State For $l=1,\dots,N_{\rm corr}+1$
\begin{quote}
(a) Compute $\mux_l(\x, t_{n+1}) := 2 \, \left(
 -f(\x, t_{n+1}) + \Dop_{\rm singular}[\mux^\ast_{l-1}](\x, t_{n+1}) \right. $ \\
\hspace{1.2in} $ \left. {}+ \pcDH[\mux](\x, t_{n+1}) + \pcDB[\mux](\x, t_{n+1}) \right) $.

(b)
Construct $\mux^\ast_l(\x,\mytau)$ over the time interval
$[t_n,t_{n+1}]$: that is, the
$K$th-order interpolant of the density in time from the data
$\{\mux_l(\x,t_{n+1}),\mux(\x,t_n),\dots,\mux(\x,t_{n-K+2}) \}$.
\end{quote}
\State Set $\mux(\x,t_{n+1}):=\mux_{N_{\rm corr}+1}(\x,t_{n+1})$.
\end{algorithmic}
\end{algorithm}

As with linear multistep methods for ordinary differential equations (ODEs), the
number of corrector steps affects numerical stability, but does not change the
order of accuracy. In our implementation, we use the forward Euler
method \eqref{eq:bie-euler} for $K=1$ and one corrector step for $K=2$,
and we have seen no evidence of instability for either.
As noted in \cref{stabrmk}, it has been proven that the forward
Euler scheme ($K=1$)
is unconditionally stable
on stationary convex domains when the spatial integrals are computed
exactly, but there is relatively little theory for 
general geometries and higher-order accurate schemes in more than one space dimension.  
Analysis of the one-dimensional case can be found in \cite{lubich1986}.
The development of a suitable stability theory remains an open problem.
For $K=4$, we have found evidence of numerical instability when no
corrector step is used, and we use an implicit formulation.
We solve \eqref{eq:bie-local-equation}, with $\Dop_{\rm singular}$ applied to
the $K$th-order interpolant of the density through
$\mux(\x,t_{n+1}),\mux(\x,t_n),\dots,\mux(\x,t_{n-K+2})$, by
fixed-point iteration started from $\mux_1(\x,t_{n+1})$ of
\cref{alg:PC-K}, until successive iterates differ by less than
$10^{-12}$ relative to $\max\bigl(1,\max_\x|\mux(\x,t_{n+1})|\bigr)$.

For moving boundaries, we seek second-order accuracy in time
and use the analog of {\em Heun's method} for ODEs.
The predictor uses the density $\mux(\x,t_n)$, constant in time, in
place of the extrapolant $\bar\mux_K$. The corrector uses the
quadratic interpolant of the density through $\mux_1(\x,t_{n+1})$,
$\mux(\x,t_n)$ and $\mux(\x,t_{n-1})$, since the local part of the
double layer potential on a moving boundary requires the density to
order $K+1$ (\cref{rmk:dlp-moving-order}).

To obtain second-order accuracy for the first few steps is straightforward
(for example, with the analog of Heun's method above).
Before \cref{alg:PC-K} can be applied for $K > 2$, however, we need to
obtain more accurate solutions at the first $K-1$ time steps to maintain the overall 
convergence rate.
We make use of what is perhaps the simplest scheme, namely 
Richardson extrapolation based on the second-order accurate marching scheme.

\section{Numerical results}
\label{sec:results}

The code is written in Fortran and compiled using \texttt{gfortran}~13.3
with the options \texttt{-O3 -march=native -funroll-loops -ffast-math}. All timings were obtained on
a laptop with a 5.1\,GHz Intel Core Ultra~7 255H processor.

We present three examples with Dirichlet boundary conditions. 
The first two have stationary
boundaries: an interior domain bounded by an adaptively
discretized smoothed Hilbert curve, and a domain
exterior to $50$ boundary components, embedded in 
a periodic unit cell. In the third example, we consider a
boundary that is simultaneously translating, rotating and 
deforming (but with {\em specified} motion). 
We report errors at the final time $T$
as 
\begin{equation}\label{eq:error-norms}
\begin{aligned}
e_\infty &= \max_i |u_{\rm comp}(\x_i,T)-u(\x_i,T)|, \\
e_2 &= \biggl(\frac{\sum_i |u_{\rm comp}(\x_i,T)-u(\x_i,T)|^2}
            {\sum_i |u(\x_i,T)|^2}\biggr)^{1/2},
\end{aligned}
\end{equation}
where $u_{\rm comp}$ is the
computed solution and the target locations
 $\{\x_i\}$ are the Chebyshev nodes in the domain on all leaf nodes of the
adaptive tree, together with the boundary nodes.
(In the second example, $e_\infty$ is divided
by $\max_i|u(\x_i,T)|$.)
We carry out mesh refinement and report the observed convergence orders $k_\infty$ and $k_2$ of $e_\infty$ and $e_2$ as
$k=\log(e_{\rm coarse}/e_{\rm fine})/\log(\dt_{\rm coarse}/\dt_{\rm fine})$,
where the subscripts refer to the coarser and finer of two successive
simulations.
We omit an order when both errors are below
the specified tolerance $\eps$.  In the first and third examples, the boundary
mesh and $\dt$ are refined together with $\dt\propto\dx^2$.  
Given that
the marching scheme has temporal error of the order
$O(\dt^K)$ and the fact that we are using $n_{\rm q}$ Gauss--Legendre nodes on each chunk,
the spatial error is of the order
$\dx^{n_{\rm q}}=O(\dt^{n_{\rm q}/2})$ (see \cref{rmk:saterr}). Thus, in order
to achieve $K$th-order convergence with respect to $\dt$,
we must have $n_{\rm q}\ge 2K$.

\subsection{Interior problem on a smoothed Hilbert-curve domain}
\label{sec:hilbert}

\begin{figure}[!th]
\centering
\begin{minipage}{0.48\linewidth}\centering
  \includegraphics[width=0.9\linewidth]{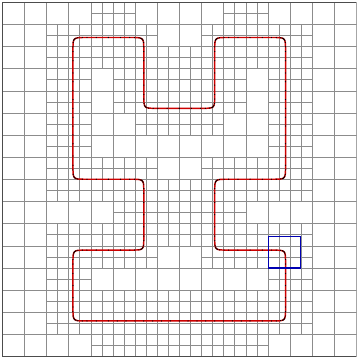}\\
  {\small (a)}
\end{minipage}\hfill
\begin{minipage}{0.48\linewidth}\centering
  \includegraphics[width=0.9\linewidth]{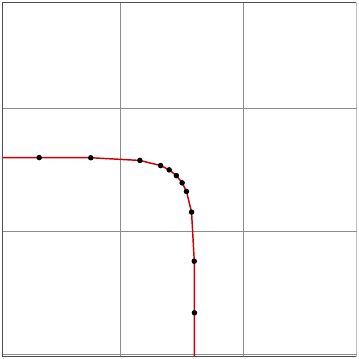}\\
  {\small (b)}
\end{minipage}
\caption{(a) The smoothed Hilbert-curve domain of
\cref{sec:hilbert} (red), the endpoints of the $256$ chunks of mesh
$L_0$ (dots), and the leaf nodes of the volume tree on $L_0$ (gray), in
the periodic box $[-1/2,1/2]^2$.  (b) Enlargement of the square
marked in (a), a smoothed corner, illustrating its shorter chunks.}
\label{fig:hilbert-geom}
\end{figure}

Let $\Omega$ be the domain bounded by a closed Hilbert curve of
order $2$, contained in the rectangle
$[-0.3,0.3]\times[-0.4,0.4]$, with smoothed corners 
(\cref{fig:hilbert-geom}). For the smoothing, if $V$ is a vertex 
of the polygonal Hilbert curve, and $A$, $B$
are its neighboring vertices, the corner is replaced by the following curve
from $P_A=V+r(A-V)$ to $P_B=V+r(B-V)$:
\begin{gather}
\y(\tau) = P_A+\tfrac{1+\tau}{2}(P_B-P_A)
   +\tfrac{|P_B-P_A|}{2}\bigl(1-f(\tau)\bigr)\,\boldsymbol{n}, \label{eq:corner-curve}
\\
f(\tau)=\tau\,\mathrm{erf}\Bigl(\frac{\alpha\tau}{\sqrt2}\Bigr)
  +\sqrt{\frac{2}{\pi}}\,\frac{1}{\alpha}\,e^{-\alpha^2\tau^2/2}, \label{eq:corner-f}
\end{gather}
for $\tau\in[-1,1]$, where $\boldsymbol{n}$ is the unit normal of the
chord $P_AP_B$ pointing towards $V$.  The function $f$ is the
convolution of $|\tau|$ with a Gaussian of standard deviation
$1/\alpha$, so the smoothed corner joins the straight edges smoothly
up to an error of size $e^{-\alpha^2/2}$.  We use $r=0.46$ and
$\alpha=8$.  The curvature reaches $|\curv|\approx 98$ at the
centers of the smoothed corners.

The coarsest boundary mesh, denoted by $L_0$, is adaptive, with
$M=256$ chunks $\{\Gamma_m,\ m=1,\dots,M\}$,
whose arclengths range from $2.3\times10^{-3}$ at the corners 
to $3.4\times10^{-2}$ on the
straight edges.  Refined meshes for convergence testing,
denoted by $L_1$ and $L_2$, are obtained by bisecting each chunk once
or twice, respectively.  Each chunk is discretized
using $n_{\rm q}=8$ Gauss--Legendre nodes.
For $L_0, L_1, L_2$, we set $\dt=\max_m|\Gamma_m|^2/8$, adjusted so that we
reach the same final time $T=1.469\times10^{-2}$. This requires
$N_T=100$, $392$ and $1570$ steps for the successively finer grids.
The chunks at the smoothed corners are about one fifteenth as long as
the longest ones, so that explicit
finite difference schemes would require about $200$ times as many steps.
We set the various algorithmic tolerances to $\eps=10^{-10}$ and use
$16\times16$ Chebyshev grids on each leaf node of the adaptive volume tree.  Because of the corners, the second condition of \eqref{eq:J-rule}
gives $\Jref=12$, $11$ and $10$ for the whole boundary on $L_0$, $L_1$
and $L_2$. These levels add to the
cost of forming the sparse matrix accounting for the local part, but
not to its size.

We consider two exact solutions,
\begin{equation}\label{eq:hilbert-exact}
u_{\rm trig}(\x,t)=\sin(4\pi x_1)\cos(\pi x_2)\,e^{-17\pi^2t},
\qquad
u_{\rm src}(\x,t)=\frac{1}{16}\sum_{j=1}^{16}\Gheat(\x-\boldsymbol{s}_j,t).
\end{equation}
The first is smooth with nonzero initial data.
For the second, the initial data are zero since the sources
$\boldsymbol{s}_j$ lie outside $\Omega$, one near each of the $16$
corners, at distances between $0.049$ and $0.076$ from $\Gamma$, so
that at early times the boundary data are concentrated near these
corners.

\begin{table}[!th]
\centering
\caption{Errors at $t=T$ and observed orders in $\dt$ for the
Hilbert-curve domain of \cref{sec:hilbert}.  $K$ is the temporal order
of the marching scheme, $M$ the number of chunks,
$N_T$ the number of time steps, and $N_{\rm vol}$ the number of
volume grid points.}
\label{tab:hilbert-conv}
{\small\setlength{\tabcolsep}{4pt}
\begin{tabular}{@{}cc rrr r rr rr@{}}
\toprule
$K$ & $u$ & mesh & $M$ & $N_T$ & $N_{\rm vol}$ & $e_\infty$ & $k_\infty$ & $e_2$ & $k_2$ \\
\midrule
1 & $u_{\rm trig}$ & $L_0$ & 256 & 100 & 176\,128 & $1.97{\times}10^{-4}$ & -- & $5.88{\times}10^{-4}$ & -- \\
 &  & $L_1$ & 512 & 392 & 388\,096 & $5.21{\times}10^{-5}$ & 0.97 & $1.67{\times}10^{-4}$ & 0.92 \\
 &  & $L_2$ & 1024 & 1570 & 835\,072 & $1.40{\times}10^{-5}$ & 0.95 & $4.69{\times}10^{-5}$ & 0.92 \\
\cmidrule(l){2-10}
 & $u_{\rm src}$ & $L_0$ & 256 & 100 & 176\,128 & $5.90{\times}10^{-3}$ & -- & $1.60{\times}10^{-3}$ & -- \\
 &  & $L_1$ & 512 & 392 & 388\,096 & $1.48{\times}10^{-3}$ & 1.01 & $4.41{\times}10^{-4}$ & 0.94 \\
 &  & $L_2$ & 1024 & 1570 & 835\,072 & $3.74{\times}10^{-4}$ & 0.99 & $1.13{\times}10^{-4}$ & 0.98 \\
\midrule
2 & $u_{\rm trig}$ & $L_0$ & 256 & 100 & 176\,128 & $1.08{\times}10^{-7}$ & -- & $8.19{\times}10^{-7}$ & -- \\
 &  & $L_1$ & 512 & 392 & 388\,096 & $7.01{\times}10^{-9}$ & 2.00 & $4.78{\times}10^{-8}$ & 2.08 \\
 &  & $L_2$ & 1024 & 1570 & 835\,072 & $4.33{\times}10^{-10}$ & 2.01 & $3.40{\times}10^{-9}$ & 1.90 \\
\cmidrule(l){2-10}
 & $u_{\rm src}$ & $L_0$ & 256 & 100 & 176\,128 & $1.87{\times}10^{-5}$ & -- & $6.44{\times}10^{-6}$ & -- \\
 &  & $L_1$ & 512 & 392 & 388\,096 & $7.37{\times}10^{-7}$ & 2.37 & $2.14{\times}10^{-7}$ & 2.49 \\
 &  & $L_2$ & 1024 & 1570 & 835\,072 & $4.70{\times}10^{-8}$ & 1.98 & $1.09{\times}10^{-8}$ & 2.14 \\
\midrule
4 & $u_{\rm trig}$ & $L_0$ & 256 & 100 & 176\,128 & $1.52{\times}10^{-10}$ & -- & $8.64{\times}10^{-10}$ & -- \\
 &  & $L_1$ & 512 & 392 & 388\,096 & $2.62{\times}10^{-12}$ & 2.97 & $1.33{\times}10^{-11}$ & 3.05 \\
 &  & $L_2$ & 1024 & 1570 & 835\,072 & $4.39{\times}10^{-12}$ & -- & $2.67{\times}10^{-11}$ & -- \\
\cmidrule(l){2-10}
 & $u_{\rm src}$ & $L_0$ & 256 & 100 & 176\,128 & $2.93{\times}10^{-5}$ & -- & $9.99{\times}10^{-6}$ & -- \\
 &  & $L_1$ & 512 & 392 & 388\,096 & $1.95{\times}10^{-7}$ & 3.67 & $5.65{\times}10^{-8}$ & 3.79 \\
 &  & $L_2$ & 1024 & 1570 & 835\,072 & $4.77{\times}10^{-11}$ & 5.99 & $1.36{\times}10^{-11}$ & 6.00 \\
\bottomrule
\end{tabular}}
\end{table}

\begin{figure}[!th]
\centering
\includegraphics[width=0.9\linewidth]{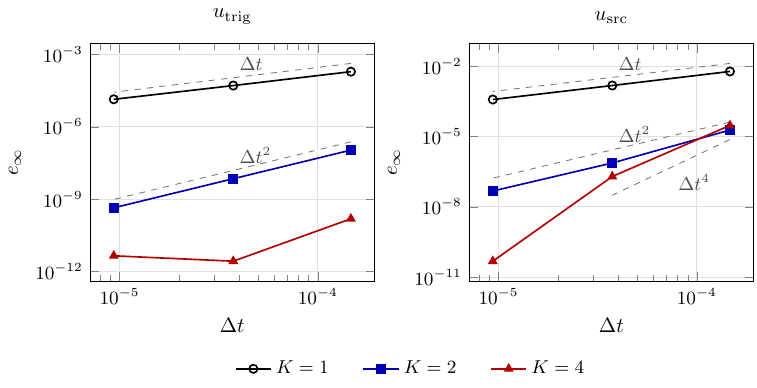}
\caption{The error $e_\infty$ of \cref{tab:hilbert-conv} as a function
of $\dt$, for the two exact solutions and the three marching schemes.
The dashed lines have slopes $1$, $2$ and, for $u_{\rm src}$, $4$.}
\label{fig:hilbert-conv}
\end{figure}

The simulation errors are shown in
\Cref{tab:hilbert-conv} and \cref{fig:hilbert-conv}.
The first- and second-order schemes converge at the expected
rate for both test problems. 
Note that the scheme is stable using an {\em explicit} marching
scheme even though the time step is very large compared to the 
finest spatial discretization ($\dt \gg \min_m|\Gamma_m|^2/8$).
 For $u_{\rm trig}$, which varies slowly in
time, the fourth-order scheme already reaches errors near the
algorithmic tolerance on $L_0$. Using $N_T=25$, $50$ and $100$ steps yields errors of
$e_\infty=7.9\times10^{-8}$, $2.5\times10^{-9}$ and
$1.5\times10^{-10}$, corresponding to numerical convergence order
estimates of $4.95$ and $4.07$.  For $u_{\rm src}$, the observed orders
are $3.7$ on $L_1$ and $6.0$ on $L_2$, where the error reaches the
tolerance.

\subsection{Exterior problem with 50 inclusions}
\label{sec:barnett}

\begin{figure}[!th]
\centering
\includegraphics[width=0.45\linewidth]{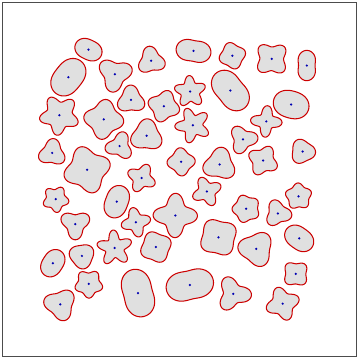}
\caption{The $50$ inclusions of \cref{sec:barnett} (gray, boundaries
in red) in the periodic box $[-1/2,1/2]^2$. The point sources
$\boldsymbol{c}_j$ (blue) are used in defining the exact solution.}
\label{fig:barnett-geom}
\end{figure}

The problem domain is the interior of the box $[-1/2,1/2]^2$, but exterior
to $50$ disjoint inclusions $D_1,\dots,D_{50}$
(\cref{fig:barnett-geom}), with periodic boundary conditions on the box.
The boundary of $D_j$ is
\begin{equation}\label{eq:inclusion-boundary}
\y_j(s)=\boldsymbol{c}_j+R_j\bigl(1+a_j\cos(w_js)\bigr)
  \begin{pmatrix}\cos(s+\theta_j)\\ \sin(s+\theta_j)\end{pmatrix},
\qquad 0\le s<2\pi,
\end{equation}
with $R_j\in[0.032,0.058]$, $a_j\in[0.10,0.30]$,
$w_j\in\{2,3,4,5\}$, random centers $\boldsymbol{c}_j$ and
random rotations $\theta_j$. The smallest distance between two inclusions is
$7.0\times10^{-3}$, and the curvature reaches $|\curv|=343$ in the
concave valleys.  We choose for an exact solution 
\begin{equation}\label{eq:barnett-exact}
u(\x,t)=0.01\sum_{j=1}^{50}\Gheat_{\rm per}(\x-\boldsymbol{c}_j,t),
\end{equation}
with zero initial data, where $\Gheat_{\rm per}$ is the periodic heat
kernel.  The sources sit at the centers of the inclusions, at
distances $d_j$ between $0.023$ and $0.049$ from $\partial D_j$, so the
boundary data are pulses that peak at the times $d_j^2/4$, between
$1.4\times10^{-4}$ and $5.9\times10^{-4}$. We set
$T=4\times10^{-4}$.
The solution is represented by a double layer potential. Since the
computational domain lies outside the inclusions, the boundary
integral equation uses the exterior limit $\frac12\mux+\Dop[\mux]$
of \eqref{eq:jump-d}.

We wish to verify that on a geometry of this
complexity, the schemes attain their temporal order and the requested
precision uniformly up to the boundary.  Thus, for simplicity, we fix the
boundary mesh and refine only $\dt$. Each boundary is divided into
$60$ chunks, uniform in $s$, with $n_{\rm q}=8$ nodes each, so that
$N_\Gamma=24\,000$, with a spatial error far below the
temporal one. We use $N_T=200$, $400$ and $800$ steps to reach $T$ as
$\dt$ is halved twice. For $K=2$, the predictor uses the density
$\mux(\x,t_n)$, constant in time, in place of the extrapolant $\bar\mux_K$.
We set the algorithmic tolerances to $\eps=10^{-9}$ and use
$16\times 16$ Chebyshev grids on the leaf nodes in the adaptive volume tree. The rule \eqref{eq:J-rule} gives $\Jref=9$, $9$ and $8$
for $N_T=200$, $400$ and $800$, set by the curvature.  In this example, $\max_i|u(\x_i,T)|=1.74$.

\begin{table}[!th]
\centering
\caption{Relative errors at $t=T$ and observed orders in $\dt$ for
the exterior problem of \cref{sec:barnett}, on a fixed boundary mesh
of $60$ chunks per inclusion with $n_{\rm q}=8$.  $K$ is the temporal
order of the marching scheme, $N_T$ the
number of time steps, and $N_{\rm vol}$ the number of volume grid
points.}
\label{tab:barnett-conv}
{\small\setlength{\tabcolsep}{4pt}
\begin{tabular}{@{}c rrr rr rr@{}}
\toprule
$K$ & $N_T$ & $\dt$ & $N_{\rm vol}$ & $e_\infty$ & $k_\infty$ & $e_2$ & $k_2$ \\
\midrule
2 & 200 & $2.00{\times}10^{-6}$ & 5\,598\,208 & $8.31{\times}10^{-6}$ & -- & $4.70{\times}10^{-6}$ & -- \\
 & 400 & $1.00{\times}10^{-6}$ & 5\,271\,808 & $2.51{\times}10^{-6}$ & 1.73 & $1.17{\times}10^{-6}$ & 2.00 \\
 & 800 & $5.00{\times}10^{-7}$ & 13\,992\,448 & $7.19{\times}10^{-7}$ & 1.81 & $2.75{\times}10^{-7}$ & 2.09 \\
\midrule
4 & 200 & $2.00{\times}10^{-6}$ & 5\,598\,208 & $5.88{\times}10^{-10}$ & -- & $1.64{\times}10^{-10}$ & -- \\
 & 400 & $1.00{\times}10^{-6}$ & 5\,271\,808 & $2.86{\times}10^{-10}$ & -- & $5.23{\times}10^{-11}$ & -- \\
\bottomrule
\end{tabular}}
\end{table}

The simulation errors are shown in 
\Cref{tab:barnett-conv}. Note that the second-order
scheme achieves (more or less) the expected convergence rates.
The fourth-order scheme achieves errors below the algorithmic tolerances
already for $N_T=200$ so that we omit the convergence rate analysis.
The requested accuracy near $\Gamma$ requires $n_{\rm q}=8$, by
\cref{rmk:saterr}, and the number of dyadic refinement levels given by
the second condition of \eqref{eq:J-rule}.
The number of volume grid points changes with $\dt$ so that
leaf nodes near $\Gamma$ have side lengths of the order
$O(\sqrt{\dt})$. In \Cref{tab:barnett-conv}, the finest level of the volume tree is $8$, $8$
and $9$ for $N_T=200$, $400$ and $800$.

\subsection{A moving, rotating, and deforming geometry}
\label{sec:feature-fish}

Our third example investigates the performance of the method
in a moving (interior) domain: one that
translates, rotates, and deforms, with localized features of high
curvature that evolve with time.  The domain $\Omega(t)$ traverses
an elliptical orbit once within the periodic box $[-1/2,1/2]^2$
over the time interval $[0,T]$.  The exact solution is
$u(\x,t)=\Gheat(\x-\boldsymbol{s},t)$ with
$\boldsymbol{s}=(0,-0.56)$, which lies outside $\Omega(t)$ for
$0\le t\le T$. The initial data are zero, and the Dirichlet data are
the values of $u$ on $\Gamma(t)$.

Let $\eta\in[0,2\pi)$ denote the material boundary parameter.  The
chunks are uniform in $\eta$.  To increase the resolution
near localized geometric features, we use the fixed nonuniform map
\begin{equation}\label{eq:feature-fish-map}
\theta = \Phi(\eta)
  = \eta -0.11\sin\eta -0.12\sin(4\eta)-0.015\sin(8\eta),
\end{equation}
for which $\min_\eta \Phi'(\eta)\approx 0.29$.  The material labels
remain fixed in time.

Let us denote the center, scale factor, and rotation angle by
\begin{equation}\label{eq:feature-fish-motion}
\begin{gathered}
\boldsymbol{c}(t) =
\begin{pmatrix}
R_{\rm c}\sin(\omega t)\\
-0.65\,R_{\rm c}\cos(\omega t)
\end{pmatrix},
\qquad
\lambda(t) = 1+0.018\sin(2\omega t),
\\
q_\alpha(t)=\sqrt{\cos^2\omega t+0.65^2\sin^2\omega t},
\\
\cos\alpha(t)=\frac{\cos\omega t}{q_\alpha(t)},\qquad
\sin\alpha(t)=\frac{0.65\sin\omega t}{q_\alpha(t)},\\
R_\alpha(t)=
\begin{pmatrix}
\cos\alpha(t) & -\sin\alpha(t)\\
\sin\alpha(t) & \cos\alpha(t)
\end{pmatrix}.
\end{gathered}
\end{equation}
Here $R_{\rm c}=0.20$, $T=4\times10^{-3}$, $\omega=2\pi/T$,
$a_0=0.1475$, and $b_0=0.0850$.  The angle $\alpha(t)$ aligns the
principal axis of the curve with the tangent direction of the
elliptical path.  The moving boundary
is then defined as
\begin{equation}\label{eq:feature-fish-curve}
\y(\eta,t)=
\boldsymbol{c}(t)
 + R_\alpha(t)
\begin{pmatrix}
a_0\,\lambda(t)\,\rho(\Phi(\eta),t)\cos\Phi(\eta)\\
b_0\,\lambda(t)\,\rho(\Phi(\eta),t)\sin\Phi(\eta)
\end{pmatrix},
\qquad \eta\in[0,2\pi).
\end{equation}
The radial profile $\rho$ defines a smooth analytic boundary with
localized high-curvature and oscillatory features.  With
\begin{equation}\label{eq:fish-lobe}
L(\theta;\theta_0,\zeta,A)
 = A\exp\{\zeta(\cos(\theta-\theta_0)-1)\},
\end{equation}
and
\begin{equation}\label{eq:fish-tuft}
P(\theta;\theta_0,\zeta,m,\varphi,A)
 = A\exp\{\zeta(\cos(\theta-\theta_0)-1)\}
   \left(\frac{1+\cos(m(\theta-\theta_0)+\varphi)}{2}\right)^2,
\end{equation}
we set, writing $\sigma=\sin(\omega t)$, $\chi=\cos(\omega t)$,
$\chi_2=\cos(2\omega t)$, and
$\beta=0.20\sigma$,
{\footnotesize
\begin{align}
\rho(\theta,t)=1
&+L(\theta;0,10,0.18)+L(\theta;0,95,0.62)
 +L(\theta;0.12\pi,28,0.08)
 +L(\theta;1.88\pi,28,0.08) \notag\\
&+L(\theta;0.50\pi+0.035\sigma,34,0.46(1+0.55\sigma))
 +L(\theta;1.50\pi-0.032\sigma,34,0.34(1-0.45\sigma)) \notag\\
&+L(\theta;1.72\pi+0.035\sigma,42,0.17(1+0.55\chi)) \notag\\
&+L(\theta;0.77\pi+\beta,30,0.98(1+0.25\chi_2))
 +L(\theta;1.23\pi+\beta,30,0.98(1-0.25\chi_2)) \notag\\
&-L(\theta;\pi+\beta,78,0.56)
 -L(\theta;0.92\pi+\beta,58,0.08)
 -L(\theta;1.08\pi+\beta,58,0.08) \notag\\
&+P(\theta;0.50\pi+0.035\sigma,13,6,0.7\omega t,
          0.13(1+0.35\sigma)) \notag\\
&+P(\theta;1.50\pi-0.032\sigma,13,5,-0.7\omega t,
          0.10(1-0.30\sigma)) \notag\\
&+P(\theta;\pi+\beta,5,9,-1.1\omega t,0.15).
\label{eq:feature-fish-rho}
\end{align}
}

We use the second-order scheme, $K=2$, so that the local part
of the double layer potential is evaluated with three terms of
\eqref{eq:DL-moving-formula}.
The boundary grid uses $n_{\rm q}=4$ Gauss--Legendre nodes per
chunk and we use $10\times10$ Chebyshev grids on each leaf node 
of the volume tree. We set the algorithmic
tolerance to $\eps=10^{-6}$ and choose the number of dyadic levels at
every step by \eqref{eq:J-rule-moving}.  The time step
is $\dt = 2\dx^2$, where $\dx=|\Gamma(0)|/(n_{\rm q}M)$ is the mean
node spacing on $\Gamma(0)$ and $|\Gamma(0)|\approx 1.51$, so that doubling $M$
quadruples the number of time steps. The runs end at $t=N_T\dt$, within
$0.1\%$ of $T$.
The chunk lengths on $\Gamma(0)$
vary between about $0.1$ and $3.7$ times the mean. For the local part, we oversample each
chunk according to its length (\cref{rmk:saterr}).

\begin{table}[!th]
\centering
\caption{Errors at $t=T$ and observed orders in $\dt$ for the
moving, rotating, and deforming domain of \cref{sec:feature-fish}.
$M$ is the number of chunks, $N_T$ the number of time
steps, $N_\Gamma=n_{\rm q}M$ the number of boundary points, and
$N_{\rm vol}$ the number of volume grid points at $t=T$, of which
$52\,465$, $89\,589$ and $158\,593$ lie in $\Omega(T)$.}
\label{tab:feature-fish-conv}
{\small\setlength{\tabcolsep}{4pt}
\begin{tabular}{@{}rrrr rr rr@{}}
\toprule
$M$ & $N_T$ & $N_\Gamma$ & $N_{\rm vol}$
& $e_\infty$ & $k_\infty$ & $e_2$ & $k_2$ \\
\midrule
250 & 876 & 1\,000 & 127\,000 & $5.88{\times}10^{-4}$ & -- & $1.85{\times}10^{-2}$ & -- \\
500 & 3504 & 2\,000 & 192\,400 & $2.48{\times}10^{-5}$ & 2.28 & $9.35{\times}10^{-4}$ & 2.16 \\
750 & 7875 & 3\,000 & 346\,300 & $3.98{\times}10^{-6}$ & 2.26 & $9.96{\times}10^{-5}$ & 2.76 \\
\bottomrule
\end{tabular}}
\end{table}

\begin{figure}[!th]
\centering
\begin{minipage}{0.31\linewidth}\centering
  \includegraphics[width=\linewidth]{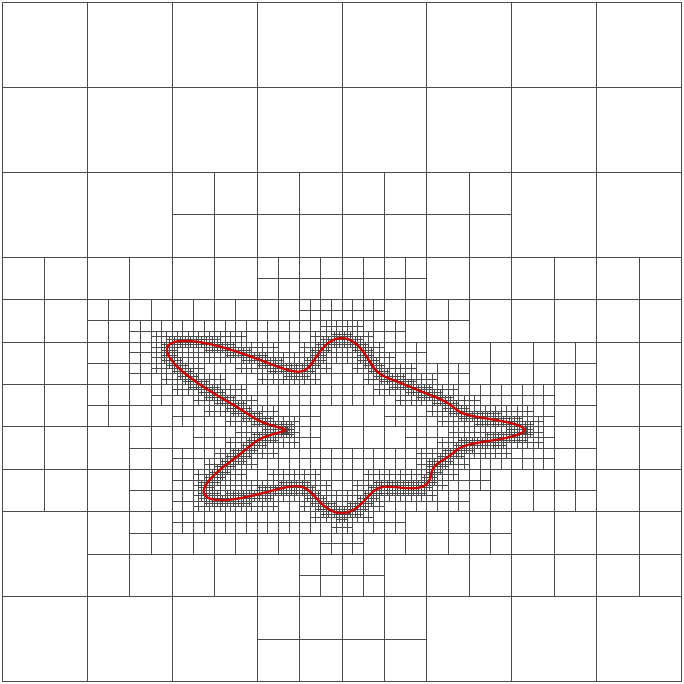}\\
  {\small (a) $t=0$,\ $N_{\rm leaf}=3475$}
\end{minipage}\hfill
\begin{minipage}{0.31\linewidth}\centering
  \includegraphics[width=\linewidth]{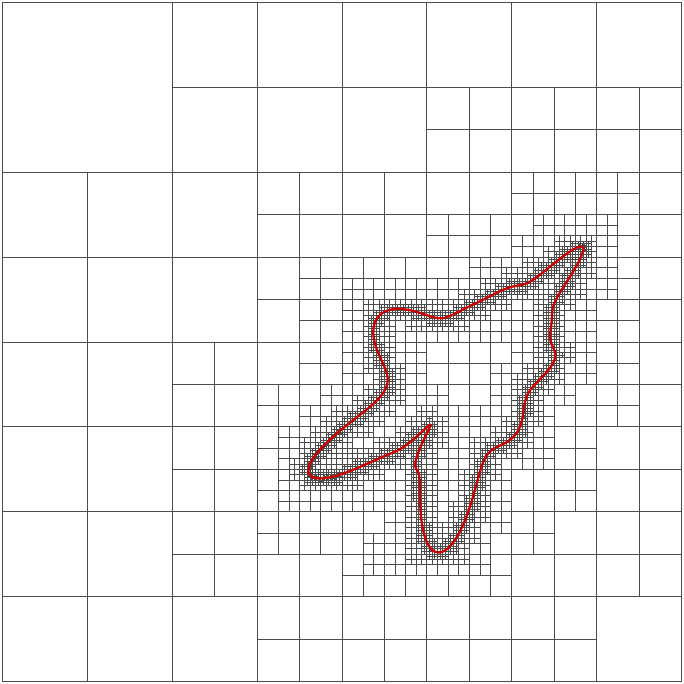}\\
  {\small (b) $t\approx T/6$,\ $N_{\rm leaf}=3655$}
\end{minipage}\hfill
\begin{minipage}{0.31\linewidth}\centering
  \includegraphics[width=\linewidth]{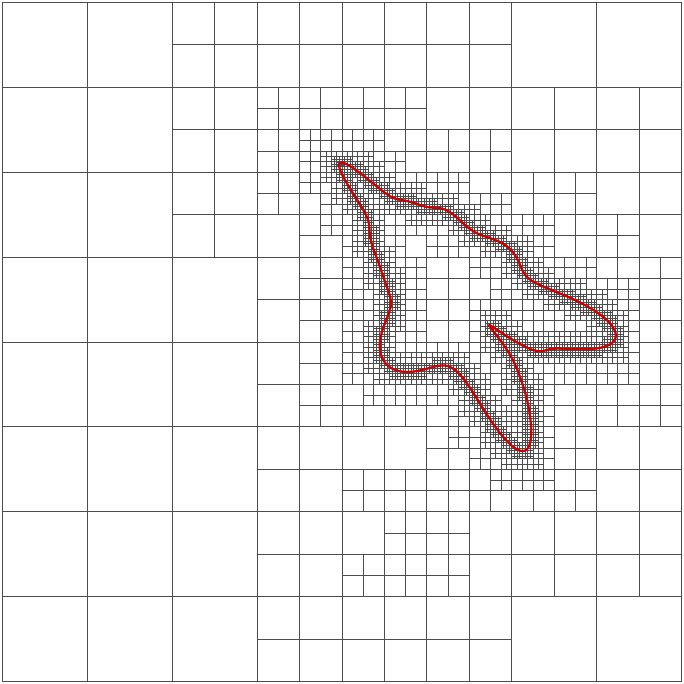}\\
  {\small (c) $t\approx 2T/6$,\ $N_{\rm leaf}=3406$}
\end{minipage}\\[6pt]
\begin{minipage}{0.31\linewidth}\centering
  \includegraphics[width=\linewidth]{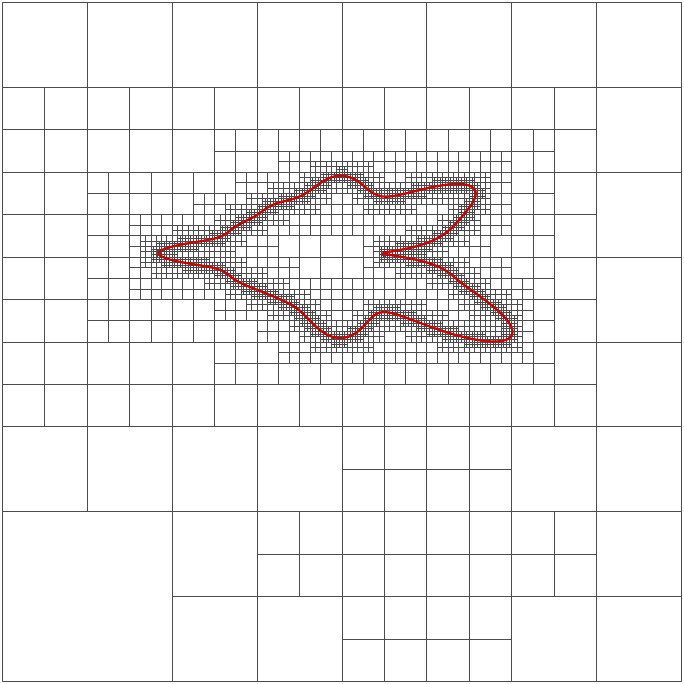}\\
  {\small (d) $t\approx 3T/6$,\ $N_{\rm leaf}=3394$}
\end{minipage}\hfill
\begin{minipage}{0.31\linewidth}\centering
  \includegraphics[width=\linewidth]{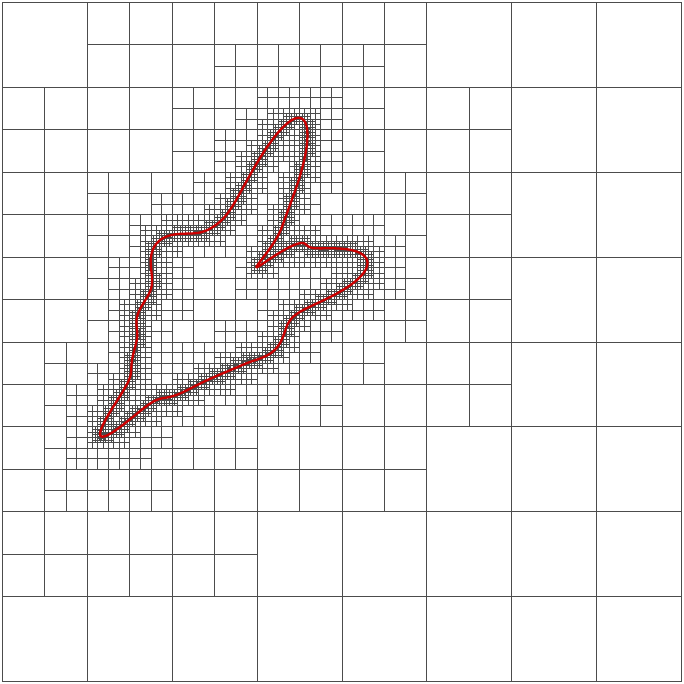}\\
  {\small (e) $t\approx 4T/6$,\ $N_{\rm leaf}=4786$}
\end{minipage}\hfill
\begin{minipage}{0.31\linewidth}\centering
  \includegraphics[width=\linewidth]{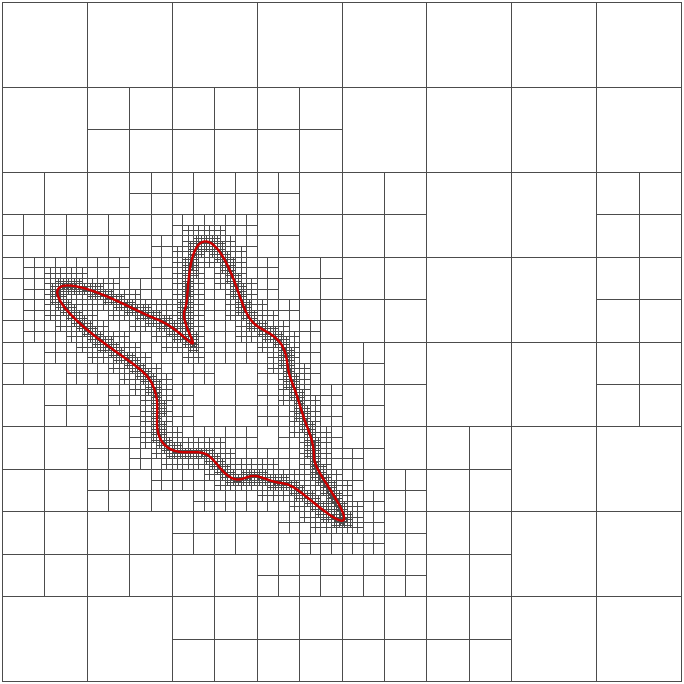}\\
  {\small (f) $t\approx 5T/6$,\ $N_{\rm leaf}=4600$}
\end{minipage}
\caption{Snapshots of the moving domain $\Omega(t)$ (red curve) and
its adaptive volume tree (leaf nodes outlined in black) at
$t = 0,\,T/6,\,2T/6,\,3T/6,\,4T/6,\,5T/6$, taken from the
$M=750$, $\eps=10^{-6}$ run in
\cref{tab:feature-fish-conv}.  Each frame is plotted at the same
scale, with the full periodic root box $[-1/2,1/2]^2$ shown as the
bounding window.}
\label{fig:feature-fish-snapshots}
\end{figure}

The simulation errors are summarized in
\Cref{tab:feature-fish-conv}.  The errors $e_\infty, e_2$
demonstrate slightly better than second-order convergence, consistent with our
expectations. The rule
\eqref{eq:J-rule-moving}, with $\curv_{\max}$ estimated from the boundary nodes, gives $\Jref$ between $3$ and $5$, with mean
$3.6$, for $M=250$, and $\Jref=3$ for $M=500$ and
$750$.
\Cref{fig:feature-fish-snapshots} shows the domain and its volume tree
at six times during the period.  The tree is automatically coarsened and 
refined, following the boundary. The number of 
leaf nodes $N_{\rm leaf}$ varies by a factor of about $1.5$ over all time steps of the $M=750$ run.

\subsection{Timings}
\label{sec:timing}

\Cref{tab:timing} lists typical single-core timings for the three examples.
The first row is for 
the second-order scheme on the finest mesh of the Hilbert-curve domain (\cref{tab:hilbert-conv}).
The second row is for the exterior problem with $50$ inclusions (\cref{tab:barnett-conv}) with
$N_T=400$, and the third to fifth rows are for the moving domain
(\cref{tab:feature-fish-conv}).

\begin{table}[!th]
\centering
\caption{Single-core timings of the second-order scheme. All times are in 
seconds. {\em Setup} is
the one-time formation of the sparse matrices corresponding to the local and
bootstrap parts for the stationary boundary examples.
For the moving boundary, setup consists of building the
difference kernel tables (see \Cref{rmk:tables}) and the initial
volume tree.
The next four columns give the mean
time per step for the history part,
the bootstrap part,
the local part,
and the construction of the bootstrap tree $\mathcal T_B$ of
\cref{alg:map-bootstrap} (moving boundary only).
The next column, labeled
{\rm step}, is the total mean cost of a single time step, which also
includes smaller tasks not listed separately.
The final column is the estimate of ``points per second'':
$N_{\rm vol}/{\rm step}$, where, for the moving boundary, $N_{\rm vol}$
is the number of volume grid points at $t=T$.}
\label{tab:timing}
{\footnotesize\setlength{\tabcolsep}{2.5pt}
\begin{tabular}{@{}l rrr r rrrr r r@{}}
\toprule
& $N_T$ & $N_\Gamma$ & $N_{\rm vol}$ & setup & hist. & boot. & local & tree & step & points/s \\
\midrule
Hilbert, $L_2$ & 1570 & 8\,192 & 835\,072 & 45 & 0.084 & 0.25 & 0.32 & -- & 0.68 & $1.22{\times}10^{6}$ \\
$50$ inclusions & 400 & 24\,000 & 5\,271\,808 & 39 & 0.80 & 0.33 & 0.0047 & -- & 1.2 & $4.26{\times}10^{6}$ \\
moving, $M=250$ & 876 & 1\,000 & 127\,000 & 1.9 & 0.041 & 0.034 & 0.015 & 0.033 & 0.13 & $9.43{\times}10^{5}$ \\
moving, $M=500$ & 3504 & 2\,000 & 192\,400 & 1.8 & 0.065 & 0.060 & 0.023 & 0.056 & 0.23 & $8.49{\times}10^{5}$ \\
moving, $M=750$ & 7875 & 3\,000 & 346\,300 & 1.9 & 0.075 & 0.100 & 0.034 & 0.075 & 0.32 & $1.08{\times}10^{6}$ \\
\bottomrule
\end{tabular}}
\end{table}

For the stationary boundaries, the setup takes less than a tenth of
the total simulation time.  On the Hilbert-curve domain the local and
bootstrap parts dominate the cost, requiring $84\%$ of the effort at each
step. For the exterior problem, the
volume tree is six times larger and the history part dominates
(requiring a single fast Gauss transform).
In this example, the solution is propagated at a rate of about four million
points per second. At each step, its local and asymptotic
parts are computed only at the boundary nodes, and the full solution at
the volume grid points is assembled only at the final time.
On a moving boundary, every
step requires rebuilding the volume tree, and the local and
bootstrap parts are evaluated directly without precomputation.
Nevertheless, the speed is quite good: the solution is propagated at a rate of
about one million points per second.
As in the exterior problem, the local and asymptotic parts are computed
at each step only at the boundary nodes.

\section{Conclusions}
\label{sec:conclusions}

We have constructed a high-order solver for the heat equation in
complex stationary and moving geometries in two dimensions, by
splitting the layer heat potentials in time into four parts and
treating each by a different method tailored to its smoothness and range. 
The history and bootstrap parts are resolved
on an adaptive grid and advanced by the fast
Gauss transform; the local part is computed on the boundary using
difference kernels on dyadically refined time intervals, with the same
number of kernel evaluations at each refinement level.
The asymptotic part is treated semi-analytically using formulas
that account for both the curvature and velocity
of the boundary.

The numerical examples establish the following:  
for stationary boundaries, the schemes of orders one, two,
and four converge at the expected rate right up to the boundary,
provided that the number of dyadic refinement levels in the local part
grows with the curvature as in
\eqref{eq:J-rule} and that the chunks carry enough nodes for the density to
be resolved. The precomputation cost is significant in the current implementation,
but amortized over all time steps. On a single core, 
we can advance the solution at a rate of 
between one and four million points per second for high precision. 
On a moving, rotating, and deforming
boundary, where the adaptive tree changes at each time step and the
local and bootstrap parts are computed on the fly at every step, 
the second-order scheme converges at the expected order as well.
In this setting, we can {\em still} advance the solution at a rate of 
about one million points per second. 
For a stationary boundary, we have shown that the number of volume grid points
is of the order $O(N_\Gamma\log^2(1/\eps))$ for $N_\Gamma$ boundary points.
Thus, the cost of the method over $N_T$ time steps is optimal, 
of the order $O(N_T N_\Gamma)$.
For a moving
boundary, we have observed, but not proved, the same growth with $N_\Gamma$. 
We have focused on Dirichlet problems here, but a solver
for Neumann and Robin problems would be based on similar equations
(\cref{sec:prelim}) and would use the same decomposition into four parts.

Several extensions are natural.  The most immediate is to develop a version
of the present algorithm in three spatial dimensions.
The overall structure of the algorithm is unchanged: 
the history, bootstrap and local parts require only a smooth quadrature rule
on surface patches rather than on curve segments, while the asymptotic expansions 
are somewhat more involved since one has to account for both 
the mean and Gauss curvatures of a stationary or moving surface.  
The second extension is to modify the fast Gauss transform to permit simulations in 
unbounded domains.
A more complex undertaking is to combine the present
work with the solvers developed in
\cite{jiang2024sirev,jiang2019arxiv,jiang2025arxiv5} to create a unified,
high-order, space-time adaptive algorithm for linear and semilinear
parabolic equations in complex moving geometries with both
nonzero initial data and a volumetric forcing function.  We believe these
tools can serve as important components in 
constructing efficient and accurate solvers for more complicated PDEs,
including the incompressible Navier--Stokes equations in
moving geometries. 
While partial results regarding stability have been proven, a more
complete theory is still lacking and needs to be
developed.
 Lastly, it would be natural to consider extensions of the 
moving boundary solver to true free-boundary problems where the boundary
motion is unknown. Stefan problems for the melting/freezing of solids,
fluid--structure interactions, and PDE-constrained shape optimization
all fall into this category.

\section*{Acknowledgments}

We would like to thank Jie Su and Shravan Veerapaneni for helpful discussions. 
Jun Wang was supported in part by the National Natural Science Foundation of China under grant 12301515, and in part by the National Key Research and Development Program of China under grant 2023YFA1008902. 
The Flatiron Institute is a division of the Simons Foundation.

\end{document}